\documentclass[11pt,a4paper,reqno]{amsart}
\usepackage{amsmath,amssymb,mathtools}
\usepackage[a4paper,margin=25mm]{geometry}
\usepackage[hidelinks]{hyperref}
\usepackage{needspace}
\newtheorem{theorem}{Theorem}
\newtheorem{lemma}{Lemma}[section]
\theoremstyle{definition}\newtheorem*{definition}{Definition}
\theoremstyle{definition}\newtheorem*{remark}{Remark}
\numberwithin{equation}{section}
\allowdisplaybreaks[2]
\newcommand{\R}{\mathbb R}
\newcommand{\dd}{\,\mathrm d}
\newcommand{\Div}{\operatorname{div}}
\newcommand{\Id}{\mathrm{Id}}
\newcommand{\loc}{\mathrm{loc}}
\newcommand{\om}{\omega_{N-1}}
\title[Sharp Liouville dichotomy and rigidity]{Sharp Liouville Dichotomy and Rigidity at the Sobolev Critical Threshold}
\author{Mohamed Jleli}
\author{Bessem Samet}
\makeatletter
\renewcommand{\@setauthors}{%
  \begin{center}
    \normalsize Mohamed Jleli\textsuperscript{a,*} and
    Bessem Samet\textsuperscript{a}
  \end{center}%
}
\makeatother
\thanks{\textsuperscript{a}Department of Mathematics, College of Science, King Saud University,\newline
P.O. Box 2455, Riyadh 11451, Saudi Arabia\newline
\textsuperscript{*}Corresponding author: Mohamed Jleli.\newline
E-mail addresses: \href{mailto:jleli@ksu.edu.sa}{\texttt{jleli@ksu.edu.sa}} (M. Jleli),\newline
\href{mailto:bsamet@ksu.edu.sa}{\texttt{bsamet@ksu.edu.sa}} (B. Samet).}
\hypersetup{pdfauthor={Mohamed Jleli and Bessem Samet}}
\begin{document}
\begin{abstract}
We establish a sharp Liouville dichotomy for $-\Delta u=f(u)$ in $\R^N$, $N\ge3$, under a critical integral condition on a continuous nonlinearity $f$ satisfying $f(0)=0$ and $f(t)>0$ for $t>0$. A nontrivial nonnegative distributional solution in $L^{2N/(N-2)}_{\loc}$ exists if and only if $f(t)=ct^{(N+2)/(N-2)}$ on some interval $(0,A]$, with $A,c>0$. Every such solution is a Sobolev bubble. The structural condition is strictly weaker than pointwise monotonicity of the critical quotient in the class considered, and requires no asymptotic power bounds. Both the structural constant and the local Lebesgue integrability threshold are optimal. The proof combines a weighted rigidity identity with a two-scale concentration argument, without assuming boundedness, radial symmetry or finite energy.
\end{abstract}
\maketitle
\section{Introduction and main result}
We consider the semilinear elliptic equation
\begin{equation}\label{eq:main}
-\Delta u=f(u)\quad\text{in }\R^N,\qquad u>0,
\end{equation}
where
\[
f\in C([0,\infty)),\qquad f(0)=0,\qquad f(t)>0\quad(t>0).
\]
Our aim is to characterize existence and classify all positive entire solutions under a critical integral structural condition on $f$.

Except in Remark (iii), we assume $N\ge3$ and set
\[
p_S=\frac{N+2}{N-2},\qquad \kappa=\frac{N}{N-2},\qquad 2^*=\frac{2N}{N-2}.
\]
The exponent $p_S$ is the critical Sobolev exponent associated with \eqref{eq:main}. The extremals of the Sobolev inequality were identified by Aubin \cite{Aubin} and Talenti \cite{Talenti}. Following the symmetry results of Gidas, Ni and Nirenberg \cite{GNN79,GNN81}, Gidas and Spruck \cite{GS} established the nonexistence of positive classical entire solutions of
\[
-\Delta u=u^p\quad\text{in }\R^N
\]
for $1<p<p_S$. Positive radial entire solutions exist for $p\ge p_S$; see also \cite{QS}. At $p=p_S$, Caffarelli, Gidas and Spruck \cite{CGS} proved that every positive classical entire solution is a Sobolev bubble, without any assumption on its behavior at infinity. More precisely,
\[
u(x)=[N(N-2)]^{(N-2)/4}
\left(\frac{\lambda}{1+\lambda^2|x-x_0|^2}\right)^{(N-2)/2},
\qquad \lambda>0,\quad x_0\in\R^N.
\]
Thus, at the critical exponent, the existence of positive solutions is accompanied by a rigidity phenomenon.

For a general nonlinearity, existence need not require global homogeneity: a bounded solution is unaffected by changes in $f$ above its supremum. In particular, if $f(t)=ct^{p_S}$ for $0<t\le A$, with $A,c>0$, every Sobolev bubble of $-\Delta u=cu^{p_S}$ with maximum at most $A$ solves \eqref{eq:main}. Such bubbles exist by scaling. The question is whether this sufficient condition is also necessary and whether it characterizes all positive entire solutions.

Following earlier work of Chen and Lin \cite{CL} and Bianchi \cite{Bianchi}, Li and Zhang \cite{LZ} established a rigidity theorem assuming that the critical quotient $f(t)/t^{p_S}$ is nonincreasing on $(0,\infty)$. In the class of positive continuous nonlinearities considered here, their result shows that every positive continuous entire solution is a Sobolev bubble and that
\[
f(t)=ct^{p_S},\qquad 0<t\le\max_{\R^N}u,
\]
for some $c>0$. No a priori boundedness, radial symmetry or finite-energy assumption is imposed. Together with the preceding construction, this gives a complete existence--nonexistence dichotomy under the pointwise condition.

Recent developments in critical Liouville theory include the work of Li, Xu, Yang and Zhuo \cite{LXYZ2025} for the fractional Laplacian and that of Zhang \cite{Zhang2026} for the $p$-Laplacian. Both contributions rely on the pointwise monotonicity of the corresponding critical quotient.

A complementary existence criterion is available for positive supersolutions. Set
\[
J(t)=\int_0^t\frac{f(s)}{s^{\kappa+1}}\dd s,\qquad t>0.
\]
Alarc\'on, Garc\'ia-Meli\'an and Quaas \cite{AGQ} proved that the inequality
\[
-\Delta u\ge f(u)\quad\text{in }\R^N\setminus\overline{B_R},\qquad u>0,
\]
admits a positive supersolution in an exterior domain if and only if $J(t)<\infty$ for some, and hence every, $t>0$. Consequently, finiteness of $J$ is necessary for the existence of continuous positive entire distributional solutions of \eqref{eq:main} (see also Lemma~\ref{lem:min}), but it is not sufficient, as shown by $f(t)=t^p$ with $\kappa<p<p_S$. We also set
\[
J_\infty=\lim_{t\to\infty}J(t)=\int_0^\infty\frac{f(s)}{s^{\kappa+1}}\dd s,
\]
with the same convention for the limiting primitives below.

For equations without scale invariance, rescaling and doubling arguments relate Liouville theorems to universal estimates; see Pol\'a\v{c}ik, Quittner and Souplet \cite{PQS} and Souplet \cite{Souplet}. More recently, Quittner and Souplet \cite{QS} obtained Liouville criteria for nonhomogeneous nonlinearities by revisiting the integral Bernstein method. In particular, they considered the weighted primitive
\begin{equation}\label{eq:Phi}
\Phi(t)=\int_0^t\frac{f(s)}{s^\kappa}\dd s.
\end{equation}
Since $\Phi(t)\le tJ(t)$, its finiteness is necessary for the existence of continuous positive entire distributional solutions. We assume throughout that $\Phi(t)<\infty$ for every $t>0$.

Their subcritical criterion yields nonexistence under the integral structural condition
\[
t\Phi'(t)\le\bar\kappa\Phi(t),\qquad t>0,
\]
for some $0<\bar\kappa<\kappa$, together with additional asymptotic power bounds at zero and infinity with exponents $p_1,p_2\in(1,p_S)$. For $f(t)=t^p$ with $p>\kappa-1$, we have
\[
\frac{t\Phi'(t)}{\Phi(t)}=p+1-\kappa.
\]
Since $p_S=2\kappa-1$, the endpoint $\bar\kappa=\kappa$ corresponds to the critical Sobolev power. At this endpoint, nonexistence cannot hold in general.

We therefore consider the critical integral structural condition
\begin{equation}\label{eq:structure}
t\Phi'(t)\le\kappa\Phi(t),\qquad t>0.
\end{equation}
Writing $g(t)=t^{-p_S}f(t)$, we see that \eqref{eq:structure} is equivalent to
\[
g(t)\le\frac{\kappa}{t^\kappa}\int_0^t s^{\kappa-1}g(s)\dd s,\qquad t>0.
\]
Thus the critical quotient is bounded above by its weighted average on $(0,t)$, rather than by each of its preceding values. Pointwise monotonicity implies this integral condition whenever $\Phi$ is finite, but the converse is false; see Remarks (iv) and (vi).

To state our main result, define
\[
F(t)=\int_0^t f(s)\dd s,\qquad R_f(t)=\frac{t^{\kappa+1}J(t)}{F(t)},\qquad t>0,
\]
with $R_f(t)=+\infty$ if $J(t)=+\infty$. No finiteness assumption on $J$ is imposed. For the critical power $f(t)=ct^{p_S}$ on $(0,A]$, direct integration gives
\[
R_f(t)=\frac{p_S+1}{p_S-\kappa}=N,\qquad 0<t\le A.
\]

\Needspace{7\baselineskip}
\begin{definition}
By a positive entire solution of \eqref{eq:main}, we mean a measurable function
\[
u\in L^{2^*}_{\loc}(\R^N),\qquad u\ge0\quad\text{a.e. in }\R^N,\qquad u\not\equiv0,
\]
such that
\begin{equation}\label{eq:weak}
-\int_{\R^N}u\Delta\varphi\dd x=\int_{\R^N}f(u)\varphi\dd x
\qquad\text{for every }\varphi\in C_c^\infty(\R^N).
\end{equation}
\end{definition}
The right-hand side of \eqref{eq:weak} is well defined under $\Phi(1)<\infty$ and \eqref{eq:structure}, as follows from the growth estimate in Remark~(i) below. As shown in Remark~(i), under the same assumptions, every such solution has a strictly positive continuous representative.

\begin{theorem}\label{thm:main}
Let $N\ge3$ and let $f\in C([0,\infty))$ satisfy $f(0)=0$, $f(t)>0$ for $t>0$, $\Phi(t)<\infty$ for every $t>0$, and \eqref{eq:structure}. Then the following assertions hold.
\begin{enumerate}
\item[(i)] For every $A>0$, $R_f(A)\ge N$. Equality holds if and only if
\begin{equation}\label{eq:power}
f(t)=ct^{p_S}\quad (0<t\le A)
\end{equation}
for some $c>0$.
\item[(ii)] Equation \eqref{eq:main} admits a positive entire solution if and only if $R_f(A)=N$ for some $A>0$.
\item[(iii)] Every positive entire solution has a continuous representative, which is bounded and has the form
\begin{equation}\label{eq:bubble}
u(x)=(a_0+a_1|x-x_0|^2)^{-(N-2)/2},\qquad a_0,a_1>0,\quad x_0\in\R^N,
\end{equation}
where $f(t)=N(N-2)a_0a_1t^{p_S}$ for $0<t\le a_0^{-(N-2)/2}$. Conversely, every such function satisfying this compatibility condition solves \eqref{eq:main}.
\end{enumerate}
\end{theorem}

\Needspace{4\baselineskip}
\begin{remark}\leavevmode
\begin{enumerate}
\item[(i)] The regularity required in the proofs follows directly from the assumptions of Theorem~\ref{thm:main}, independently of its conclusion. Indeed, by \eqref{eq:structure}, $t\mapsto t^{-\kappa}\Phi(t)$ is nonincreasing. Hence, for $t\ge1$,
\[
f(t)=t^\kappa\Phi'(t)\le\kappa t^{\kappa-1}\Phi(t)\le\kappa\Phi(1)t^{p_S}.
\]
By continuity of $f$ on $[0,1]$, we obtain
\[
0\le f(t)\le C(1+t^{p_S}),\qquad t\ge0.
\]
Since $u\in L^{2^*}_{\loc}(\R^N)$ and $2^*/p_S=2N/(N+2)$, we have $f(u)\in L^{2N/(N+2)}_{\loc}(\R^N)$. Thus, local elliptic regularity and Sobolev embedding give
\[
u\in W^{2,2N/(N+2)}_{\loc}(\R^N)\subset H^1_{\loc}(\R^N).
\]
Set $v=1+u$ and $a(x)=f(u(x))/(1+u(x))$. Then $-\Delta v=a(x)v$ and
\[
0\le a(x)\le C(1+u(x)^{p_S-1}),\qquad a\in L^{N/2}_{\loc}(\R^N),
\]
where the last inclusion follows from $(p_S-1)N/2=2^*$. By the local Br\'ezis--Kato theorem \cite{BK} (see also \cite[Lemma B.3, pp.~269--271]{Struwe}), $u\in L^q_{\loc}(\R^N)$ for every finite $q>1$. The above growth bound yields $f(u)\in L^q_{\loc}(\R^N)$ for every such $q$. By local elliptic regularity and Sobolev embedding,
\[
u\in W^{2,q}_{\loc}(\R^N)\cap C^{1,\alpha}_{\loc}(\R^N),
\qquad 1<q<\infty,\quad 0<\alpha<1.
\]
Since $u\ge0$, $u\not\equiv0$ and $-\Delta u\ge0$, the strong minimum principle gives $u>0$ in $\R^N$ for its continuous representative. In the sequel, we use this representative and the equation $-\Delta u=f(u)$ almost everywhere.

\item[(ii)] The exponent $2^*$ in the definition of solution is optimal in the scale of local Lebesgue spaces, both for existence and for classification. Indeed, given $1\le q<2^*$, choose
\[
\max\left\{\kappa,1+\frac{2q}{N}\right\}<p<p_S
\]
and set $f(t)=t^p$. Then $\Phi(t)=t^{p+1-\kappa}/(p+1-\kappa)$ and
\[
t\Phi'(t)=(p+1-\kappa)\Phi(t)<\kappa\Phi(t),\qquad
R_f(A)=\frac{p+1}{p-\kappa}>N\quad(A>0).
\]
Nevertheless, setting
\[
\beta=\frac{2}{p-1},\qquad
c=[\beta(N-2-\beta)]^{1/(p-1)},\qquad
u(x)=c|x|^{-\beta}\quad(x\ne0),
\]
we have $-\Delta u=u^p$ in $\R^N\setminus\{0\}$. By the choice of $p$,
\[
\frac{N-2}{2}<\beta<N-2,\qquad q\beta<N,\qquad p\beta=\beta+2<N.
\]
Hence $u\in L^q_{\loc}(\R^N)\setminus L^{2^*}_{\loc}(\R^N)$ and $u^p\in L^1_{\loc}(\R^N)$. Moreover, integrating by parts outside $B_\varepsilon=\{x:|x|<\varepsilon\}$, the boundary terms are $O(\varepsilon^{N-2-\beta})$ and tend to zero as $\varepsilon\to0^+$. Thus $u$ satisfies \eqref{eq:weak} in $\R^N$, although $R_f(A)>N$ for every $A>0$. Since $u$ is unbounded near the origin, it is not a Sobolev bubble. This proves the optimality of $2^*$ in the scale of local Lebesgue spaces.

\item[(iii)] Theorem~\ref{thm:main} is restricted to $N\ge3$, since nonexistence of continuous positive entire distributional solutions holds in dimensions $N=1,2$ without any structural condition on $f$. For $N=1$, this follows immediately from the strict concavity of any positive entire solution of \eqref{eq:main}. For $N=2$, the circular mean $\bar u$ satisfies
\[
-r\bar u'(r)=\frac1{2\pi}\int_{B_r} f(u(x))\dd x.
\]
Consequently, for some $C>0$,
\[
\bar u(r)\le\bar u(1)-C\log r,\qquad r\ge1,
\]
which contradicts the positivity of $u$.

\item[(iv)] Within the class of continuous positive nonlinearities for which $\Phi$ is finite, our integral structural condition is strictly weaker than the pointwise monotonicity condition of Li and Zhang \cite{LZ}. We emphasize that Li and Zhang allow locally bounded nonlinearities without a sign restriction. In the semilinear case, our classification result also relaxes the pointwise monotonicity and two-sided critical power bounds imposed by Zhang \cite{Zhang2026}. The quasilinear case and Harnack estimates are not addressed here.

For $0<\varepsilon<1$, consider
\[
f(t)=t^{p_S}\bigl[\kappa+\varepsilon(\kappa-t)e^{-t}\bigr].
\]
Since $(\kappa-t)e^{-t}\ge-e^{-(\kappa+1)}$ for all $t>0$ and $\kappa>1$, we have $f(t)>0$ for all $t>0$. Moreover, $f$ extends continuously to zero with $f(0)=0$.
A direct computation yields
\[
\Phi(t)=t^\kappa(1+\varepsilon e^{-t}),\qquad
\kappa\Phi(t)-t\Phi'(t)=\varepsilon t^{\kappa+1}e^{-t}>0.
\]
Thus \eqref{eq:structure} is satisfied. However,
\[
\frac{\dd}{\dd t}\left(\frac{f(t)}{t^{p_S}}\right)=\varepsilon(t-\kappa-1)e^{-t},
\]
which changes sign. Moreover, $t\Phi'(t)/\Phi(t)\to\kappa$ as $t\to0^+$. Consequently, neither the pointwise condition of Li and Zhang nor the strict structural inequality of Quittner and Souplet \cite{QS} associated with $\Phi$ is satisfied. Nevertheless, Theorem~\ref{thm:main} yields nonexistence of positive entire solutions of \eqref{eq:main}. Furthermore, since $f(t)\sim\kappa(1+\varepsilon)t^{p_S}$ as $t\to0^+$, we have
\[
\lim_{t\to0^+}R_f(t)=N,\qquad R_f(t)>N\quad(t>0).
\]
This shows that attainment of the bound $N$, rather than merely convergence to it, is essential for existence.

\item[(v)] Our result applies to nonlinearities having no asymptotic power exponent at zero or infinity. Indeed, for $0<\varepsilon<(\kappa-1)/2$, set
\[
h(s)=\kappa-\varepsilon+\varepsilon\sin\bigl(\log(1+|s|)\bigr),\qquad s\in\R,
\]
and define
\[
\Phi(t)=\exp\left(\int_0^{\log t}h(s)\dd s\right),\qquad
f(t)=t^{\kappa-1}h(\log t)\Phi(t),\qquad t>0.
\]
Since $1<\kappa-2\varepsilon\le h\le\kappa$, both $\Phi$ and $f$ tend to zero at zero, and $t\Phi'(t)=h(\log t)\Phi(t)\le\kappa\Phi(t)$. Thus $\Phi$ is indeed the primitive \eqref{eq:Phi} of $f$ and \eqref{eq:structure} holds. Moreover, direct integration yields
\[
\liminf_{t\to0^+}\frac{\log f(t)}{\log t}=p_S-\varepsilon-\frac{\varepsilon}{\sqrt2},\qquad
\limsup_{t\to0^+}\frac{\log f(t)}{\log t}=p_S-\varepsilon+\frac{\varepsilon}{\sqrt2},
\]
with the same identities as $t\to\infty$. Thus $f$ has no asymptotic power exponent at either zero or infinity. In addition, $\sup_{t>0}t\Phi'(t)/\Phi(t)=\kappa$. Consequently, this example satisfies neither the asymptotic power assumptions nor the strict structural inequality in the subcritical criterion of Quittner and Souplet \cite{QS} discussed above. Nevertheless, Theorem~\ref{thm:main} yields nonexistence, since $h$ is not identically equal to $\kappa$ on any interval $(-\infty,s_0]$. Notice also that equality in \eqref{eq:structure} occurs at infinitely many positive amplitudes. Hence nonexistence requires neither strict inequality at every amplitude nor a uniform gap from the critical structural constant.

\item[(vi)] We next give an example in the existence regime for which the pointwise monotonicity condition fails. For $0<\varepsilon<1/2$, define
\[
\Phi(t)=t^\kappa\bigl[1-\varepsilon(1-t^{-2\kappa})_+^2\bigr],\qquad f(t)=t^\kappa\Phi'(t),
\]
where $s_+=\max\{s,0\}$. Clearly, \eqref{eq:structure} is satisfied, since $t^{-\kappa}\Phi(t)$ is nonincreasing. Moreover,
\[
f(t)=\kappa t^{p_S},\qquad 0<t\le1,
\]
whereas, for $t>1$,
\[
\frac{f(t)}{t^{p_S}}=\kappa\left(1-\varepsilon-2\varepsilon t^{-2\kappa}+3\varepsilon t^{-4\kappa}\right).
\]
In particular, $f$ is continuous and strictly positive on $(0,\infty)$: the expression in parentheses is at least $1-4\varepsilon/3>0$. Its critical quotient is increasing for $t>3^{1/(2\kappa)}$. Thus the pointwise monotonicity condition of Li and Zhang \cite{LZ} does not hold. Nevertheless, Theorem~\ref{thm:main} establishes existence and shows that all positive entire solutions are precisely the Sobolev bubbles satisfying
\[
-\Delta u=\kappa u^{p_S},\qquad \max_{\R^N}u\le1.
\]
Indeed, $t^{-\kappa}\Phi(t)$ is strictly decreasing for $t>1$, so the critical power identity cannot hold on a larger initial interval.

\item[(vii)] The structural constant $\kappa$ in \eqref{eq:structure} is optimal. Indeed, for any $\delta>0$, consider $f(t)=t^{p_S+\delta}$. Then
\[
t\Phi'(t)=(\kappa+\delta)\Phi(t),\qquad
R_f(t)=\frac{p_S+\delta+1}{p_S+\delta-\kappa}<N.
\]
On the other hand, the corresponding equation admits positive radial entire solutions, since $p_S+\delta>p_S$. These solutions are not Sobolev bubbles. Therefore, neither the sharp integral bound nor the existence criterion nor the rigidity conclusion of Theorem~\ref{thm:main} remains valid if $\kappa$ is replaced by any larger constant.
\end{enumerate}
\end{remark}

The proof rests on two ingredients. First, we extend the critical $P$-function identity of Ciraolo, Farina and Polvara \cite{CFP} to nonlinearities satisfying \eqref{eq:structure}. Combined with estimates for spherical minima, this identity gives the classification of bounded and singular limiting profiles. Second, to rule out unbounded solutions, we select concentration centers by elementary maximizations on balls and use a normalization based on $J$. The inner limit is a Sobolev bubble and the outer limit a Newtonian potential, with different Newtonian coefficients by construction. A weighted estimate of the trace-free Hessian forces these coefficients to coincide. A related concentration argument for a conditional Harnack inequality in the critical $p$-Laplacian setting was developed by Qin and Zhang \cite{QinZhang2026}, using a Pohozaev identity in the intermediate region. Here the matching follows instead from the weighted rigidity identity.

Section 2 contains the auxiliary lemmas, and Section 3 is devoted to the proof of Theorem~\ref{thm:main}.

\section{Auxiliary lemmas}
Write $B_r(z)$ for the open ball of radius $r$ centered at $z$, and set
\[
B_r=B_r(0),\qquad \om=|\mathbb S^{N-1}|,\qquad b=\frac{2}{N-2}=\kappa-1.
\]
Unless otherwise stated, $f$ satisfies the assumptions of Theorem~\ref{thm:main}. We use the positive continuous representatives provided by Remark~(i). The positive constants $C,c$ may vary.

We first establish two estimates for the spherical minima of positive solutions. The first will be used in the compactness argument, while the second will play a crucial role in the classification of singular limiting profiles.

\begin{lemma}\label{lem:min}
Let $u\in C(\R^N)$ be a positive distributional solution of \eqref{eq:main} (without assuming $\Phi(1)<\infty$ or \eqref{eq:structure}). For every $z\in\R^N$, set
\[
m_z(r)=\min_{|x-z|=r}u(x).
\]
Then, for every $r>0$,
\begin{equation}\label{eq:min}
r^2m_z(r)^bJ(m_z(r))\le C_N:=\frac{(N-2)^2(N-1)}2.
\end{equation}
More precisely, setting
\[
s=r^{2-N},\qquad w(s)=m_z(r),\qquad
Z(s)=\left(\frac{s}{w(s)}\right)^b,\qquad d(s)=\frac{sw'(s)}{w(s)},
\]
we have, for almost every $S>0$,
\begin{equation}\label{eq:strongmin}
\frac{J(w(S))}{C_N}\le
\left(1-\frac{d(S)^2}{N-1}\right)Z(S)-\int_0^S(1-d(s)^2)Z'(s)\dd s.
\end{equation}
\end{lemma}
\begin{proof}
By translation, we may assume that $z=0$. Set $m=m_0$.

\emph{Step 1. Reduction to one dimension.} By continuity of $u$ and the minimum principle, $m$ is continuous and nonincreasing, with $m(r)=\inf_{B_r}u$. Thus $w(s)=m(s^{-1/(N-2)})$ is continuous and nondecreasing. With the change of variable of Alarc\'on, Garc\'ia-Meli\'an and Quaas \cite[(4.2)]{AGQ}, we claim that
\begin{equation}\label{eq:w}
-w''(s)\ge G(s):=\frac{f(w(s))}{(N-2)^2s^{\kappa+1}},\qquad s>0,
\end{equation}
in the sense of distributions. Fix $0<a<c$ and $\epsilon>0$, and let $h_\epsilon$ solve
\[
-h_\epsilon''=G-\epsilon\quad\text{in }(a,c),\qquad h_\epsilon(a)=w(a),\quad h_\epsilon(c)=w(c).
\]
Set $s(x)=|x|^{2-N}$ and $\psi_\epsilon(x)=u(x)-h_\epsilon(s(x))$ in the annulus $a<s(x)<c$. Since $\Delta s=0$ and $|\nabla s|^2=(N-2)^2s^{\kappa+1}$, we have
\[
-\Delta \psi_\epsilon=f(u)-f(w(s))+\epsilon(N-2)^2s^{\kappa+1}.
\]
Moreover, $\psi_\epsilon\ge0$ on the boundary of the annulus. If $\psi_\epsilon$ attained a negative minimum at an interior point $x_0$, then $u(x_0)=w(s(x_0))$, because $h_\epsilon(s(x))$ is constant on each sphere. The continuous right-hand side would therefore be strictly positive in a neighborhood of $x_0$, contradicting the strong minimum principle. Consequently, $w\ge h_\epsilon$ on $[a,c]$.

Letting $\epsilon\downarrow0$ gives $w\ge h_0$, where $-h_0''=G$ with the same boundary values. If $-H''=G$ on $(0,\infty)$, then $h_0-H$ is the affine interpolant of $w-H$ at $a$ and $c$. Since $a$ and $c$ are arbitrary, $w-H$ is concave, proving \eqref{eq:w}.

\emph{Step 2. Behavior at zero.} By \eqref{eq:w}, $w$ is concave, hence locally absolutely continuous, and $-w''$ is a nonnegative measure. Since $w$ is positive and nondecreasing, $w(0+)$ exists and is finite. If $w(0+)>0$, continuity and positivity of $f$ give $-w''(s)\ge c_0s^{-\kappa-1}$ for sufficiently small $s>0$. Integrating from $s$ to a fixed small differentiability point $s_0$ yields
\[
w'(s)\ge w'(s_0)+\frac{c_0}{\kappa}(s^{-\kappa}-s_0^{-\kappa})\ge c_1s^{-\kappa}
\]
for almost every sufficiently small $s>0$. Since $\kappa>1$, taking $s_0$ smaller if necessary and integrating over $(s,s_0)$ yields
\[
w(s_0)-w(s)\ge \frac{c_1}{\kappa-1}\left(s^{1-\kappa}-s_0^{1-\kappa}\right)\longrightarrow+\infty
\quad\text{as }s\downarrow0,
\]
contradicting the positivity of $w$. Thus $w(0+)=0$, and by concavity,
\[
0\le d=\frac{sw'}w\le1\quad\text{a.e. on }(0,\infty).
\]

\emph{Step 3. Integral estimate.} To obtain an estimate for $J(w(S))$, set
\[
K(s)=\left(\frac{s}{w(s)}\right)^{\kappa+1}.
\] Since $b=\kappa-1$ and $\kappa+1=(N-1)b$, direct differentiation gives
\[
Z'=\frac{bZ}{s}(1-d)\ge0,\qquad K(w')^2=Zd^2,\qquad K'(w')^2=(N-1)d^2Z'.
\]
These identities hold almost everywhere. We use the right derivative of $w$ as the right-continuous, nonincreasing representative of $w'$. Let $0<\epsilon<S$ be two continuity points of this representative. The absolutely continuous part of the measure $-\mathrm d((w')^2)$ has density $-2w'w''_{\mathrm{ac}}$, and its singular part is nonnegative. Thus, multiplying \eqref{eq:w} for its absolutely continuous part by $w'/w^{\kappa+1}\ge0$, integrating, and using $t=w(s)$, we obtain
\[
\int_{w(\epsilon)}^{w(S)}\frac{f(t)}{t^{\kappa+1}}\dd t
\le-\frac{(N-2)^2}{2}\int_{(\epsilon,S)} K\,\mathrm d((w')^2).
\]
By integration by parts and the above identities,
\begin{align*}
-\int_{(\epsilon,S)} K\,\mathrm d((w')^2)
&=Z(\epsilon)d(\epsilon)^2-Z(S)d(S)^2+(N-1)\int_\epsilon^S d^2Z'\dd s\\
&=(N-1-d(S)^2)Z(S)-(N-1-d(\epsilon)^2)Z(\epsilon)\\
&\quad -(N-1)\int_\epsilon^S(1-d^2)Z'\dd s.
\end{align*}
Dropping the nonpositive second term, using the definition of $C_N$, and letting $\epsilon\downarrow0$, we obtain \eqref{eq:strongmin} by monotone convergence.
In particular, $J(w(S))\le C_NZ(S)$, so $J$ is finite on $(0,\infty)$ since $w(S)>0$ and $f$ is continuous. Since $Z(S)=r^{-2}m(r)^{-b}$ for $S=r^{2-N}$, this gives \eqref{eq:min} for almost every $r>0$, and hence for every $r>0$ by continuity.
\end{proof}

We will use two consequences of superharmonicity. For every continuous positive superharmonic function $u$ in $\R^N$, with $m_z(r)=\min_{|x-z|=r}u(x)$, the weak Harnack inequality \cite[Theorem 8.18]{GT} on a larger ball (applied to smooth regularizations if necessary), together with the minimum principle, gives
\begin{equation}\label{eq:harnack}
\int_{B_r(z)}u^p\dd x\le C_p r^Nm_z(r)^p\quad(0<p<\kappa).
\end{equation}
Also, comparison with harmonic functions on annuli with zero data on the outer sphere, followed by passage to infinity, gives
\begin{equation}\label{eq:lower}
u\ge A\text{ on }B_\rho(z)\quad\Longrightarrow\quad
u(x)\ge A(\rho/|x-z|)^{N-2}\quad(|x-z|\ge\rho).
\end{equation}
In particular, every fixed positive entire solution satisfies $u(x)\ge c(1+|x|)^{2-N}$. We use the local Poisson estimates and maximum principles of \cite{GT}.

Before establishing the rigidity identity, we derive a few consequences of the structural condition. Set
\[
D(t)=\kappa\Phi(t)-t\Phi'(t)\ge0.
\]
If $J(1)<\infty$, integration by parts, using $\Phi(t)/t\le J(t)\to0$ as $t\downarrow0$, gives
\begin{equation}\label{eq:parts}
J(t)=\frac{\Phi(t)}t+\int_0^t\frac{\Phi(s)}{s^2}\dd s,\qquad
\int_0^t\frac{D(s)}{s^2}\dd s=bJ(t)-\kappa\frac{\Phi(t)}t.
\end{equation}
In particular,
\begin{equation}\label{eq:Jbound}
0<tJ'(t)=\Phi'(t)\le\kappa\frac{\Phi(t)}t\le bJ(t),\qquad f(t)\le bt^\kappa J(t).
\end{equation}
Thus $J$ is increasing, $t^{-b}J(t)$ is nonincreasing, and $\Phi(t)=tJ(t)-\int_0^tJ(s)\dd s$.

The following lemma extends the critical $P$-function identity of Ciraolo, Farina and Polvara \cite{CFP} to continuous nonlinearities satisfying \eqref{eq:structure}. In the critical power case $f(t)=ct^{p_S}$, we have $D\equiv0$ and $P=2\Delta v/N$.

\begin{lemma}\label{lem:identity}
Let $u$ be a positive entire solution of \eqref{eq:main}. By Lemma~\ref{lem:min}, $J(t)<\infty$ for every $t>0$. Define
\[
v=u^{-b},\qquad T=D^2v-\frac{\Delta v}{N}\Id,\qquad c_N=\frac{b^2(N-1)}N,
\]
\begin{equation}\label{eq:P}
P=\frac{|\nabla v|^2}{v}+b^2\left((\kappa+1)\frac{\Phi(u)}u-bJ(u)\right).
\end{equation}
Then $P$ is continuous and locally in $W^{1,q}$ for every finite $q>1$, and
\begin{equation}\label{eq:identity}
\Div(u^2\nabla P)=2u^{2+b}|T|^2+2c_N f(u)D(u)\ge0
\end{equation}
in distributions.
\end{lemma}
\begin{proof}
\emph{Step 1. Computation of the gradient of $P$.} Set
\[
K=\frac{|\nabla v|^2}{v},\qquad L=\Delta v,\qquad a=\frac{N-1}{N}.
\]
By \eqref{eq:main} and $v=u^{-b}$,
\[
\nabla v=-bu^{-\kappa}\nabla u,\qquad
L=b\kappa u^{-\kappa-1}|\nabla u|^2+bu^{-\kappa}f(u).
\]
Since $K=b^2u^{-\kappa-1}|\nabla u|^2$ and $\kappa/b=N/2$, we have $L=NK/2+b\Phi'(u)$. Define
\[
B=L+\frac{bD(u)}u=\frac N2K+b\kappa\frac{\Phi(u)}u.
\]
Differentiating the last expression and using $\nabla u/u=-\nabla v/(bv)$ gives
\[
\nabla B=\frac Nv D^2v\nabla v-\frac{NK}{2v}\nabla v
-\frac{\kappa}{v}\left(\Phi'(u)-\frac{\Phi(u)}u\right)\nabla v.
\]
Substituting $D^2v=T+(L/N)\Id$ and $L=NK/2+b\Phi'(u)$, we obtain
\[
\nabla B=\frac Nv T\nabla v+\frac{D(u)}{uv}\nabla v.
\]
On the other hand, since $2b\kappa/N=b^2$, \eqref{eq:P} reads
\[
P=\frac2N B+b^2\left(\kappa\frac{\Phi(u)}u-bJ(u)\right).
\]
Using $tJ'(t)=\Phi'(t)$ and $\kappa-b=1$, we find
\[
\frac{\dd}{\dd t}\left(\kappa\frac{\Phi(t)}t-bJ(t)\right)=-\frac{D(t)}{t^2}.
\]
Consequently, $\nabla P=2\nabla B/N-b^2D(u)\nabla u/u^2$. Substituting the expression for $\nabla B$ and using $v^{2-N}=u^2$ and $b^2/2+b/N=c_N$ yields
\begin{equation}\label{eq:flux}
Z:=\frac{u^2}2\nabla P=v^{1-N}T\nabla v-c_ND(u)\nabla u.
\end{equation}

\emph{Step 2. Computation of the weighted divergence.} Set
\[
\mathcal A=D^2v-L\Id+aB\Id=T+a(B-L)\Id.
\]
Since $B-L=bD(u)/u$ and $\nabla v=-bu^{-\kappa}\nabla u$, \eqref{eq:flux} becomes $Z=v^{1-N}\mathcal A\nabla v$. Commutation of distributional derivatives gives $\Div\mathcal A=a\nabla B$. Hence, writing $\xi=\nabla v$, the product rule yields
\begin{align*}
v^{N-1}\Div Z
&=|T|^2+a(B-L)L+a\nabla B\cdot\xi
-\frac{N-1}{v}\mathcal A\xi\cdot\xi\\
&=|T|^2+a(B-L)L+aK\left(\frac{D(u)}u-(N-1)(B-L)\right),
\end{align*}
where the terms containing $T\xi\cdot\xi$ cancel because $aN=N-1$. Now $(N-1)b=\kappa+1$ and $bL-\kappa K=b^2\Phi'(u)$ give
\[
v^{N-1}\Div Z=|T|^2+a\frac{D(u)}u(bL-\kappa K)
=|T|^2+c_N\frac{D(u)\Phi'(u)}u.
\]
Finally, $v^{1-N}=u^{2+b}$ and $u^\kappa\Phi'(u)=f(u)$ imply
\[
\Div(u^2\nabla P)=2u^{2+b}|T|^2+2c_Nf(u)D(u)\ge0.
\]
To justify these calculations, recall from Remark~(i) that $u>0$ and $u\in W^{2,q}_{\loc}$ for every finite $q>1$. Thus $v\in W^{2,q}_{\loc}\cap C^1$ and $P,B\in W^{1,q}_{\loc}\cap C$, so the chain rules hold almost everywhere. For $q>N$, $D^2v-L\Id\in L^q_{\loc}$ and $v^{1-N}\nabla v\in W^{1,q}_{\loc}$. Testing $\Div(D^2v-L\Id)=0$ against this multiplier times a compactly supported smooth function is justified by Sobolev approximation. The identity therefore holds in distributions without differentiating $f$.
\end{proof}

We record two consequences of the rigidity identity. First, if $U>0$ is locally in $W^{2,q}$ for every finite $q>1$ on a connected open set and
\[
D^2(U^{-b})-\frac{\Delta(U^{-b})}{N}\Id=0,
\]
then, taking the divergence in distributions, we obtain $(N-1)\nabla\Delta(U^{-b})/N=0$. Hence $U^{-b}$ is a quadratic polynomial of the form $a|x|^2+\xi\cdot x+d$.

Second, let $U>0$ be continuous and let $P\in W^{1,2}_{\loc}\cap L^\infty(B_{2R})$ satisfy $\Div(U^2\nabla P)\ge2E$ in $B_{2R}$, where $E\ge0$ is locally integrable. We claim that
\begin{equation}\label{eq:energy}
\int_{B_R}(E+U^2|\nabla P|^2)\dd x\le\frac C{R^2}\int_{B_{2R}\setminus B_R}U^2\dd x,
\end{equation}
where $C$ depends only on the bound for $P$ and the cutoff constant. Indeed, choose $\chi_R\in C_c^\infty(B_{2R})$ with $0\le\chi_R\le1$, $\chi_R=1$ on $B_R$, and $|\nabla\chi_R|\le C/R$. Set $P_+=P+1+\|P\|_{L^\infty(B_{2R})}\ge1$. Testing with $\chi_R^2P_+$ and using Young's inequality, we obtain
\begin{align*}
2\int E\chi_R^2P_++\int U^2\chi_R^2|\nabla P|^2
&\le-2\int U^2\chi_RP_+\nabla P\cdot\nabla\chi_R\\
&\le\frac12\int U^2\chi_R^2|\nabla P|^2+2\int U^2 P_+^2|\nabla\chi_R|^2.
\end{align*}
Absorbing the first term on the right-hand side, using $P_+\ge1$ and the support of $\nabla\chi_R$, yields \eqref{eq:energy}. The test is justified by nonnegative smooth mollifications of the bounded, compactly supported $W^{1,2}$ function $\chi_R^2P_+$, using convergence in $W^{1,2}$ and dominated convergence in the term involving $E$. In particular, $C$ is independent of $R$ if $P$ is uniformly bounded. We apply \eqref{eq:energy} only to everywhere regular functions or regular approximants.

We next record the normalization used throughout the proof. Given $A,Q>0$ and a center $z$, set
\begin{equation}\label{eq:scale}
\lambda=(A^bQ)^{-1/2},\qquad U(x)=\frac{u(z+\lambda x)}A,\qquad f_A(t)=\frac{f(At)}{A^\kappa Q}.
\end{equation}
Since $1+b=\kappa$, we have
\[
-\Delta U=\frac{\lambda^2}{A}f(AU)=f_A(U).
\] Substitution $s=A\tau$ in the defining integrals gives
\[
J_A(t)=\frac{J(At)}{Q},\qquad \Phi_A(t)=\frac{\Phi(At)}{AQ}.
\]
In particular $\kappa\Phi_A(t)-t\Phi_A'(t)=D(At)/(AQ)\ge0$, so the structural condition and the preceding estimates are preserved. Integrating $0\le J_j'/J_j\le b/t$ from one positive amplitude to another gives, for any such primitive $J_j$,
\begin{equation}\label{eq:ratioJ}
J_j(1)\min(1,t^b)\le J_j(t)\le J_j(1)\max(1,t^b).
\end{equation}

We next establish compactness of normalized solutions, allowing unbounded values along the sequence. The limits, called profiles, retain the integral estimates of Lemma~\ref{lem:min} and the rigidity inequality of Lemma~\ref{lem:identity}. A pole is a point at which the profile tends to $+\infty$ and its negative Laplacian has a positive atom. The complement of the set of poles is called the regular set. Compactness follows from local estimates for $U_j^{-b/2}$; the last part of the lemma treats translations of the profiles.

\begin{lemma}\label{lem:compact}
Let $U_j$ be positive entire solutions corresponding to nonlinearities $f_j$ satisfying the assumptions of Theorem~\ref{thm:main}, and denote their primitives and rigidity quantities by $J_j,\Phi_j,P_j,T_j$. Assume
\begin{enumerate}
\item[(a)] $J_j(U_j)\le C$ on $B_{R_j}$ for some fixed $C$ and $R_j\to\infty$;
\item[(b)] $U_j(0)\ge a>0$ and either $\liminf_j J_j(1)>0$ or there is a bounded sequence $y_j$ with $\sup_j U_j(y_j)<\infty$.
\end{enumerate}
Then, after extraction of a subsequence, the following assertions hold.

\smallskip
\noindent\textup{(i) \textit{Estimates and compactness.}} On each fixed compact set, for all sufficiently large $j$,
\begin{equation}\label{eq:grad}
|\nabla U_j|\le C_1U_j^{1+b/2},\qquad |P_j|\le C_1,
\end{equation}
with $C_1$ depending only on $C$ in (a) and $N$. There exist a nonnegative, nondecreasing, locally Lipschitz function $J$ on $(0,\infty)$, a positive superharmonic function $U$, and a locally finite set $\Sigma\subset\R^N$ such that
\[
J_j\longrightarrow J\quad\text{in }C_{\loc}((0,\infty)),\qquad
U_j\longrightarrow U\quad\text{in }L^1_{\loc}(\R^N).
\]
On $\R^N\setminus\Sigma$, the convergence of $U_j$ is in $C^1_{\loc}$ and weakly in $W^{2,q}_{\loc}$ for every finite $q>1$. Every $z\in\Sigma$ is a pole, with $U(x)\ge c|x-z|^{2-N}$ off the poles and $-\Delta U$ having an atom at $z$. Moreover,
\[
U_j^{-b/2}\longrightarrow U^{-b/2}\quad\text{locally uniformly in }\R^N,
\]
where $U^{-b/2}=0$ at the poles. In particular, $U_j(x_j)\to\infty$ whenever $x_j\to z\in\Sigma$.

\smallskip
\noindent\textup{(ii) \textit{Integral estimates.}} The spherical minima of $U$ (with $U=+\infty$ at the poles) inherit concavity in $s=r^{2-N}$, the bounds $0\le d\le1$, $Z'\ge0$, and estimates \eqref{eq:min}--\eqref{eq:strongmin} with $J$ in place of $J_j$.

\smallskip
\noindent\textup{(iii) \textit{Limiting reaction and rigidity.}} Set $\zeta=J(0+)$, $j_0=J-\zeta$, and define
\begin{equation}\label{eq:limPhi}
\Phi_*(t)=tJ(t)-\int_0^tJ(s)\dd s=tj_0(t)-\int_0^t j_0(s)\dd s.
\end{equation}
Then $\Phi_j\to\Phi_*$ locally uniformly on $[0,\infty)$, and, on the regular set,
\begin{equation}\label{eq:limitH}
0\le-\Delta U\le\kappa U^b\Phi_*(U),\qquad
-\Delta U=U^{\kappa+1}J'(U)\quad\text{a.e. on }\{\nabla U\ne0\}.
\end{equation}
The function
\begin{equation}\label{eq:shiftP}
P_U=b^2\left(\frac{|\nabla U|^2}{U^{\kappa+1}}+(\kappa+1)\frac{\Phi_*(U)}U-bj_0(U)\right)
\end{equation}
is bounded, continuous and locally in $W^{1,q}$ for all finite $q>1$ on the regular set, and
\begin{equation}\label{eq:limitP}
\Div(U^2\nabla P_U)\ge2U^{2+b}|T_U|^2,\qquad T_U=D^2(U^{-b})-\frac{\Delta(U^{-b})}{N}\Id.
\end{equation}
For every ball $B$ with $\partial B\cap\Sigma=\varnothing$,
\begin{equation}\label{eq:MP}
P_U(x)\le\max_{\partial B}P_U\qquad(x\in B\setminus\Sigma).
\end{equation}
\smallskip
\noindent\textup{(iv) \textit{Translations.}} If $J(1)>0$ and $z_k$ are regular points with $U(z_k)\ge a>0$, a subsequence of $U(z_k+\cdot)$ converges in the same sense to a profile with all these properties and the same primitive $J$. Its origin is regular if the amplitudes $U(z_k)$ stay bounded, and is a pole if they tend to infinity.
\end{lemma}
\begin{proof}
\emph{Step 1. Comparison and gradient estimates.} We first obtain estimates independent of the local maximum of $U_j$. By (a), (b) and \eqref{eq:ratioJ},
\[
J_j(1)\min(1,a^b)\le J_j(U_j(0))\le C.
\]
Thus $(J_j(1))$ is bounded. By \eqref{eq:Jbound} and \eqref{eq:ratioJ}, $(J_j)$ is uniformly bounded and equi-Lipschitz on each compact subinterval of $(0,\infty)$. By the Arzel\`a--Ascoli theorem and a diagonal extraction,
\[
J_j\longrightarrow J\qquad\text{locally uniformly on }(0,\infty).
\]
The limit $J$ is nonnegative, nondecreasing and locally Lipschitz. Moreover, by (a) and \eqref{eq:Jbound},
\begin{equation}\label{eq:localreaction}
0<f_j(U_j)\le C' U_j^\kappa\qquad\text{on }B_{R_j},
\end{equation}
where $C'$ depends only on the bound in (a) and $N$.

Fix $y$ in a compact set and write $A=U_j(y)\ge a'>0$, $R=2A^{-b/2}$. Choose a maximum point $z$ of
\[
x\longmapsto (R-|x-y|)U_j(x)^{b/2}
\]
on $\overline B_R(y)$. The maximum is positive, so $z$ is an interior point. Set $B=U_j(z)$ and $d=R-|z-y|$. By maximality,
\[
dB^{b/2}\ge RA^{b/2}=2.
\]
Since $d\le R$, we have $B\ge A$ and $B^{-b/2}\le d/2$. If $|x-z|<B^{-b/2}$, then $R-|x-y|\ge d/2$, and maximality gives $(d/2)U_j(x)^{b/2}\le dB^{b/2}$. Thus
\[
U_j\le2^{2/b}B\quad\text{on }B_{B^{-b/2}}(z).
\]
Since $A\ge a'$, the ball $\overline B_R(y)$ lies in $B_{R_j}$ for sufficiently large $j$, uniformly in $y$ on the chosen compact set. Define
\[
W(\xi)=\frac{U_j(z+B^{-b/2}\xi)}{B},\qquad \xi\in B_1.
\]
Then
\[
W(0)=1,\qquad 0<W\le 2^{2/b}\quad\text{in }B_1.
\]
Moreover, by the equation satisfied by $U_j$, we have
\[
-\Delta W=\left(B^{-b}\frac{f_j(BW)}{BW}\right)W.
\]
By \eqref{eq:localreaction}, the coefficient on the right-hand side satisfies
\[
0\le B^{-b}\frac{f_j(BW)}{BW}\le C'W^b\le 4C'.
\]
Since $W(0)=1$, Harnack's inequality \cite[Theorem 8.20]{GT} gives $W\ge c>0$ on $B_{1/2}$, where $c$ depends only on $C'$ and $N$. Thus,
\[
U_j\ge cB\qquad\text{on }B_{B^{-b/2}/2}(z).
\]
Using \eqref{eq:lower} outside this ball and the above estimate inside the ball, together with $B(B^{-b/2})^{N-2}=1$, we obtain
\[
U_j(x)\ge c(|x-z|+B^{-b/2})^{2-N},\qquad x\in\R^N.
\]
Moreover, since $B\ge A$ and $|z-y|\le2A^{-b/2}$,
\[
|x-z|+B^{-b/2}\le |x-y|+3A^{-b/2}.
\]
Consequently, after changing the constant $c$, we have
\begin{equation}\label{eq:comparison}
U_j(x)\ge c\bigl(|x-y|+U_j(y)^{-b/2}\bigr)^{2-N}\qquad(x\in\R^N).
\end{equation}
The constant $c$ depends only on the bound in (a) and $N$. The threshold for $j$ may depend on the fixed compact set and on $a'$. Applying \eqref{eq:comparison} with $y=0$, and using (b), we obtain
\[
U_j(x)\ge c(|x|+a^{-b/2})^{2-N},\qquad x\in\R^N.
\]
In particular, $(U_j)$ is uniformly bounded away from zero on each compact set. Therefore, for $y$ in any fixed compact set, \eqref{eq:comparison} holds for all sufficiently large $j$, uniformly in $y$.

We next use \eqref{eq:comparison} to obtain an upper bound on a ball whose radius is determined by the value at its center. Fix $R>0$. By the preceding lower bound, there exists $a_R>0$ such that $U_j\ge a_R$ in $B_R$ for all sufficiently large $j$. Set $c_2=c^{b/2}$, where $c$ is the constant in \eqref{eq:comparison}, and choose $0<c_1<c_2/2$. For $x\in B_R$, set $t=U_j(x)$ and
\[
r_x=c_1t^{-b/2},\qquad R'=R+c_1a_R^{-b/2}.
\]
Then $B_{r_x}(x)\subset B_{R'}$ for every $x\in B_R$. Hence, for sufficiently large $j$, \eqref{eq:comparison} holds uniformly for $y\in B_{r_x}(x)$. In particular,
\[
|x-y|+U_j(y)^{-b/2}\ge c_2t^{-b/2}.
\]
Since $|x-y|<c_1t^{-b/2}$, we obtain
\[
U_j(y)\le C_2 t.
\]
Combining this estimate with \eqref{eq:localreaction}, we obtain
\[
\sup_{B_{r_x}(x)}U_j\le C_2t,\qquad \sup_{B_{r_x}(x)}f_j(U_j)\le C_3t^\kappa.
\]
By the interior gradient estimate for the Poisson equation,
\[
|\nabla U_j(x)|\le C(r_x^{-1}t+r_xt^\kappa)
\le C(t^{1+b/2}+t^{\kappa-b/2})=Ct^{1+b/2}.
\]
The constant depends only on the bound in (a) and $N$. Moreover, by \eqref{eq:P},
\[
P_j=b^2\left(\frac{|\nabla U_j|^2}{U_j^{\kappa+1}}+(\kappa+1)\frac{\Phi_j(U_j)}{U_j}-bJ_j(U_j)\right).
\]
Using the gradient estimate, (a), and the bound $\Phi_j(t)/t\le bJ_j(t)/\kappa$ in \eqref{eq:Jbound}, we obtain $|P_j|\le C_1$. This proves \eqref{eq:grad}.

\emph{Step 2. Compactness and poles.} Fix $1<p<\kappa$. To control the zero set of the limiting inverse power and obtain $L^1_{\loc}$ compactness, we first show that, for every $R>0$,
\begin{equation}\label{eq:localLp}
\sup_j\int_{B_R}U_j^p\dd x<\infty.
\end{equation}
If $\liminf_j J_j(1)>0$, \eqref{eq:min} at radius one gives
\[
\min_{|x|=1}U_j(x)\le\max\left\{1,\left(\frac{C_N}{J_j(1)}\right)^{1/b}\right\}.
\]
Choosing $y_j$ as a minimizer on the unit sphere, we see that in either alternative of (b) there is a bounded sequence $(y_j)$ with $(U_j(y_j))$ bounded. Fix $R>0$ and choose $R'>R+\sup_j|y_j|$. By the minimum principle, $\min_{|x|=R'}U_j(x)\le U_j(y_j)$. Applying \eqref{eq:harnack} on $B_{R'}$ gives
\[
\int_{B_R}U_j^p\dd x\le C_p(R')^N U_j(y_j)^p.
\]
This proves \eqref{eq:localLp}.

Set
\[
\rho_j=U_j^{-b/2}.
\]
By \eqref{eq:grad},
\[
|\nabla\rho_j|=\frac b2 U_j^{-1-b/2}|\nabla U_j|\le\frac b2 C_1
\]
on every fixed compact set, for all sufficiently large $j$. Moreover, by Step 1, $(U_j)$ is uniformly bounded away from zero on compact sets. Consequently, $(\rho_j)$ is locally uniformly bounded and equi-Lipschitz on balls. By the Arzel\`a--Ascoli theorem and a diagonal extraction,
\[
\rho_j\longrightarrow\rho\qquad\text{locally uniformly in }\R^N,
\]
where $\rho\ge0$ is locally Lipschitz. Define
\[
\Sigma=\{x\in\R^N:\rho(x)=0\},\qquad
U(x)=\begin{cases}\rho(x)^{2-N},&x\notin\Sigma,\\+\infty,&x\in\Sigma.\end{cases}
\]
Since $U_j=\rho_j^{2-N}$, we have $U_j(x)\to U(x)$ at every $x$, with the extended value $+\infty$ allowed. By \eqref{eq:localLp} and Fatou's lemma, $U\in L^p_{\loc}(\R^N)$, and hence $\Sigma$ has Lebesgue measure zero. Furthermore, for every measurable $E\subset B_R$, H\"older's inequality gives
\[
\int_E U_j\dd x\le |E|^{1-1/p}\left(\int_{B_R}U_j^p\dd x\right)^{1/p}.
\]
Thus $(U_j)$ is uniformly integrable on $B_R$. By Vitali's theorem,
\[
U_j\longrightarrow U\qquad\text{in }L^1_{\loc}(\R^N).
\]
Since $-\Delta U_j\ge0$, it follows that $-\Delta U\ge0$ in distributions. In particular, $\mu=-\Delta U$ is a locally finite nonnegative Radon measure.

Let $K$ be a compact subset of $\R^N\setminus\Sigma$. Since $\rho>0$ there, the local uniform convergence of $\rho_j$ gives uniform upper and positive lower bounds for $U_j$ on a neighborhood of $K$. By \eqref{eq:localreaction}, the reactions $f_j(U_j)$ are also uniformly bounded there. Local Poisson estimates and Sobolev embedding yield, after extraction,
\[
U_j\longrightarrow U\qquad\text{in }C^1_{\loc}(\R^N\setminus\Sigma)
\]
and weakly in $W^{2,q}_{\loc}(\R^N\setminus\Sigma)$ for every finite $q>1$. In particular, $\mu$ has no atoms outside $\Sigma$.

If $z\in\Sigma$ and $x_j\to z$, then the local uniform convergence gives $\rho_j(x_j)\to\rho(z)=0$. Thus $U_j(x_j)\to\infty$. Also, applying \eqref{eq:comparison} with $y=z$ and letting $j\to\infty$, we obtain
\[
U(x)\ge c|x-z|^{2-N},\qquad x\notin\Sigma,
\]
where $c>0$ is independent of $z$. We now show that $\Sigma$ is locally finite. For every $z\in\R^N$, the local Newtonian representation of $U$ gives
\begin{equation}\label{eq:atom}
\lim_{r\downarrow0}r^{N-2}\frac{1}{|\partial B_r(z)|}\int_{\partial B_r(z)}U\,\mathrm dS=\frac{\mu(\{z\})}{(N-2)\om},
\end{equation}
initially along almost every radius. Indeed, near $z$, $U$ is the sum of the Newtonian potential of the restriction of $\mu$ to a ball about $z$ and a harmonic function. Using the spherical mean identity
\[
\frac{1}{\om}\int_{\mathbb S^{N-1}}|r\omega-y|^{2-N}\,\mathrm d\omega
=\max(r,|y|)^{2-N},
\]
which follows from the harmonic mean-value property, and applying dominated convergence to $(r/\max(r,|y|))^{N-2}$ against the translated local measure gives \eqref{eq:atom}. The harmonic part tends to zero after multiplication by $r^{N-2}$. Since $\Sigma$ has Lebesgue measure zero, the preceding lower bound on $U$ yields, for every $z\in\Sigma$ and almost every sufficiently small $r>0$,
\[
\frac{r^{N-2}}{|\partial B_r(z)|}\int_{\partial B_r(z)}U\,\mathrm dS\ge c.
\]
Letting $r\downarrow0$ and using \eqref{eq:atom}, we obtain
\[
\mu(\{z\})\ge c(N-2)\om>0.
\]
Since $\mu$ is locally finite and the lower bound is independent of $z$, $\Sigma$ is locally finite. The function $U$ is positive and superharmonic with the indicated values at the poles: off $\Sigma$ it is continuous, while the pole lower bound forces its superharmonic representative to take the value $+\infty$ at each $z\in\Sigma$.

\emph{Step 3. Integral estimates for the limit.} We show that both inequalities of Lemma~\ref{lem:min} remain valid at the limit. Fix $z\in\R^N$ and $r>0$, and set
\[
m_j(r)=\min_{|x-z|=r}U_j(x),\qquad m(r)=\min_{|x-z|=r}U(x),
\]
where $U=+\infty$ at the poles. Since $\Sigma$ is locally finite, each sphere of positive radius contains a regular point. By the definition of $\rho_j$ and $\rho$,
\[
m_j(r)=\left(\max_{|x-z|=r}\rho_j(x)\right)^{2-N},\qquad
m(r)=\left(\max_{|x-z|=r}\rho(x)\right)^{2-N}.
\]
Since the second maximum is positive, the local uniform convergence of $\rho_j$ yields $m_j(r)\to m(r)$ for every $r>0$.

In the variable $s=r^{2-N}$, the nondecreasing concave functions $w_j$ converge pointwise to a finite positive concave function $w$. Bounds on a slightly larger interval give uniform local Lipschitz bounds by concavity, so convergence is locally uniform. At a differentiability point of $w$ where all $w_j'$ exist, for small $h>0$ concavity gives
\[
\frac{w_j(s+h)-w_j(s)}h\le w_j'(s)\le\frac{w_j(s)-w_j(s-h)}h.
\]
Letting $j\to\infty$ and then $h\downarrow0$, we obtain $w_j'\to w'$ almost everywhere. By the definitions of $Z_j,d_j$ and the formula for $Z_j'$ in Lemma~\ref{lem:min},
\[
Z_j\to Z,\qquad d_j\to d,\qquad Z_j'\to Z'\qquad\text{a.e. on }(0,\infty).
\]
In particular, $0\le d\le1$ and $Z'\ge0$. The local uniform convergence of $J_j$ and the convergence of $m_j(r)$ allow us to pass directly to the limit in \eqref{eq:min}.

Let $S>0$ be a point of the above almost-everywhere convergence at which the inequalities \eqref{eq:strongmin} for all $j$ hold. Since $(1-d_j^2)Z_j'\ge0$, Fatou's lemma gives, for $0<\epsilon<S$,
\[
\frac{J(w(S))}{C_N}\le \left(1-\frac{d(S)^2}{N-1}\right)Z(S)-\int_\epsilon^S(1-d^2)Z'\dd s.
\]
Letting $\epsilon\downarrow0$ proves \eqref{eq:strongmin} for the limiting profile.

\emph{Step 4. Limiting equation and rigidity inequality.} We divide the argument into three parts.

\emph{Convergence of the primitives.} By \eqref{eq:ratioJ}, $(J_j)$ is uniformly bounded on $(0,T]$ for each $T>0$. Moreover,
\[
\Phi_j(t)=tJ_j(t)-\int_0^t J_j(s)\dd s.
\]
Hence, by dominated convergence, $\Phi_j(t)\to\Phi_*(t)$ for each $t>0$. Since $0\le\Phi_j'\le bJ_j$ by \eqref{eq:Jbound}, the convergence is uniform on $[0,T]$, with $\Phi_*(0)=0$.

Although $J_j(0+)=0$ for every $j$, the limit $\zeta=J(0+)$ need not vanish. By the definition of $j_0$ in \eqref{eq:limPhi},
\[
\Phi_*(t)=tj_0(t)-\int_0^t j_0(s)\dd s,
\qquad 0\le\frac{\Phi_*(t)}{t}\le j_0(t)\longrightarrow0\quad(t\downarrow0).
\]
By local Lipschitz regularity, $\Phi_*'=tJ'=tj_0'\ge0$ almost everywhere. By \eqref{eq:structure}, $t^{-\kappa}\Phi_j(t)$ is nonincreasing. Its pointwise limit $t^{-\kappa}\Phi_*(t)$ is also nonincreasing, and hence
\[
0\le t\Phi_*'(t)\le\kappa\Phi_*(t)\qquad\text{for a.e. }t>0.
\]
Since $j_0(0+)=0$, integration gives
\[
j_0(t)=\int_0^t\frac{\Phi_*'(s)}s\dd s.
\]
Using the same integration by parts as in \eqref{eq:parts} (the boundary term vanishes because $\Phi_*(t)/t\to0$), we obtain
\begin{equation}\label{eq:j0}
0\le tj_0'(t)\le\kappa\frac{\Phi_*(t)}t\le bj_0(t),\qquad\text{for a.e. }t>0.
\end{equation}
Hence $j_0$ is either identically zero or strictly positive on $(0,\infty)$. By passage to the limit, \eqref{eq:ratioJ} also holds for $J$. In particular, $J$ is either identically zero or strictly positive on $(0,\infty)$.

\emph{Identification of the reaction.} On compact subsets of the regular set, the reactions $H_j=f_j(U_j)$ converge weakly in $L^q$, for every finite $q>1$, to $G=-\Delta U$. By \eqref{eq:Jbound},
\[
0\le H_j\le\kappa U_j^b\Phi_j(U_j).
\]
Passing to the limit gives the first inequality in \eqref{eq:limitH}. In order to identify $G$ on the set $\{\nabla U\ne0\}$, we use the identity
\[
\nabla\Phi_j(U_j)=U_j^{-\kappa}H_j\nabla U_j.
\]
By the uniform convergence of $U_j$, $\nabla U_j$, and $\Phi_j$ on the corresponding compact sets, and the weak convergence of $H_j$, passing to the limit in distributions yields
\[
\nabla\Phi_*(U)=U^{-\kappa}G\nabla U.
\]
By the coarea formula, the preimage of the exceptional set of amplitudes at which $\Phi_*'=tJ'$ is not defined is negligible on $\{\nabla U\ne0\}$. Therefore, by the chain rule,
\[
U J'(U)\nabla U=U^{-\kappa}G\nabla U\qquad\text{a.e. on }\{\nabla U\ne0\}.
\]
Dividing by a nonzero component of $\nabla U$ gives the second equality in \eqref{eq:limitH}.

\emph{Rigidity and the maximum principle.} By \eqref{eq:P}, \eqref{eq:shiftP} and the preceding convergences,
\[
P_j+b^3\zeta\longrightarrow P_U\qquad\text{locally uniformly on }\R^N\setminus\Sigma.
\]
The constant $b^3\zeta$ compensates for the replacement of $J$ by $j_0=J-\zeta$. The local $W^{2,q}$ bounds on $U_j$ and the local Lipschitz bounds on the primitives give uniform local $W^{1,q}$ bounds on $P_j$. Hence,
\[
\nabla P_j\rightharpoonup\nabla P_U\qquad\text{weakly in }L^q_{\loc}(\R^N\setminus\Sigma).
\]
Moreover, by \eqref{eq:grad}, $P_U$ is bounded on its regular set.

Let $0\le\varphi\in C_c^\infty(\R^N\setminus\Sigma)$. By \eqref{eq:identity},
\[
-\int U_j^2\nabla P_j\cdot\nabla\varphi\dd x
\ge2\int\varphi U_j^{2+b}|T_j|^2\dd x.
\]
The left-hand side passes to the limit because the coefficient converges uniformly and the gradients converge weakly. On the right, $T_j\rightharpoonup T_U$ in $L^2$ locally, by weak convergence of the Hessians of $U_j^{-b}$. Weak lower semicontinuity applied to $\sqrt{\varphi}\,U_j^{1+b/2}T_j$ proves \eqref{eq:limitP}.

Finally, let $B$ be a ball with $\partial B\cap\Sigma=\varnothing$. For every $j$, $U_j^2$ is continuous and strictly positive on $\overline B$. By \eqref{eq:identity} and the weak maximum principle,
\[
P_j(x)+b^3\zeta\le \max_{\partial B}(P_j+b^3\zeta),\qquad x\in B.
\]
Since $\partial B$ is a compact subset of the regular set, the convergence on $\partial B$ is uniform. Passing to the limit at each $x\in B\setminus\Sigma$ gives \eqref{eq:MP}. Notice that the maximum principle is applied to the regular functions $P_j$, even when $B$ contains poles of the limit.

\emph{Step 5. Translations of a profile.} To preserve all the preceding properties under translation, we approximate each translated profile by a translated member of the original sequence. Let $(z_k)$ be a sequence of regular points such that $U(z_k)\ge a>0$, and assume $J(1)>0$. By Step 2, we may choose $j(k)\to\infty$ such that
\[
\begin{aligned}
&\|U_{j(k)}(z_k+\cdot)-U(z_k+\cdot)\|_{L^1(B_k)}\le1/k,\\
&\|\rho_{j(k)}(z_k+\cdot)-\rho(z_k+\cdot)\|_{L^\infty(B_k)}\le1/k,\\
&|U_{j(k)}(z_k)-U(z_k)|\le1/k,\qquad z_k+B_k\subset B_{R_{j(k)}}.
\end{aligned}
\]
Set $\widetilde U_k(x)=U_{j(k)}(z_k+x)$. Then, for sufficiently large $k$,
\[
\widetilde U_k(0)\ge a/2,\qquad J_{j(k)}(\widetilde U_k)\le C\text{ on }B_k,
\qquad J_{j(k)}(1)\longrightarrow J(1)>0.
\]
Thus $(\widetilde U_k)$ satisfies (a) and (b). Applying the preceding part of the proof and extracting a subsequence, we obtain a profile $\widetilde U$ with the same primitive $J$. By the choice of $j(k)$,
\[
U(z_k+\cdot)\longrightarrow\widetilde U\quad\text{in }L^1_{\loc}(\R^N),
\qquad
\rho(z_k+\cdot)\longrightarrow\widetilde U^{-b/2}\quad\text{locally uniformly in }\R^N,
\]
where the inverse power is extended by zero at the poles of $\widetilde U$. On any compact subset of its regular set, the second convergence gives uniform upper and positive lower bounds for the translates of $U$ on a neighborhood of the compact set and excludes translated poles there. By \eqref{eq:limitH}, the corresponding reactions are uniformly bounded. Local Poisson estimates yield convergence in $C^1_{\loc}$ and weakly in $W^{2,q}_{\loc}$ on the regular set of $\widetilde U$, for every finite $q>1$. Finally, evaluating the inverse-power convergence at zero shows that the origin is regular if $(U(z_k))$ is bounded and is a pole if $U(z_k)\to\infty$. This completes the proof.
\end{proof}

We will also use the following consequence of the Newtonian comparison: if $-\Delta U$ has an atom of mass $(N-2)\om m_0$ at $z$, then
\begin{equation}\label{eq:atomlower}
U(x)\ge m_0|x-z|^{2-N}.
\end{equation}
Indeed, subtract the Green potential of the atom in $B_R(z)$, compare using positivity, and let $R\to\infty$. For distributional superharmonic functions the same argument follows by first mollifying with a nonnegative radial approximate identity; outside the mollified atom its Green potential is $m_0(|x-z|^{2-N}-R^{2-N})$. The inequality holds almost everywhere and pointwise off the poles. The difference in \eqref{eq:atomlower} is nonnegative and superharmonic in distributions.

We next show that a suitable translated limit makes the rigidity function constant. The difficulty is that a maximizing sequence may approach zero amplitude or a pole.

\begin{lemma}\label{lem:maxprofile}
Let $U$ be a profile of Lemma~\ref{lem:compact} with $J(1)>0$ and $S=\sup_{\R^N\setminus\Sigma}P_U>0$. A limit of translations of $U$ has rigidity function identically $S$ on its regular set. It is either a regular Sobolev bubble with reaction $ct^{p_S}$ and maximum $M$, where
\begin{equation}\label{eq:bubbleJ}
j_0(t)=\frac cb t^b,\quad \Phi_*(t)=\frac c\kappa t^\kappa\quad(0<t\le M),\qquad S=\frac{b^2c}{\kappa}M^b,
\end{equation}
or a single Newtonian pole, in which case $J$ is constant. In the bubble case the original profile satisfies $U\le M$ and has no poles.
\end{lemma}
\begin{proof}
\emph{Step 1. Exclusion of small amplitudes.} We first show that a maximizing sequence for $P_U$ can be chosen with amplitudes bounded away from zero. To this end, we penalize small values of $U$. Write $G=-\Delta U$ and set, on the regular set,
\[
\mathcal L w=U^{-2}\Div(U^2\nabla w),\qquad P_\epsilon=P_U-\epsilon U^{-1/2}\quad(\epsilon>0).
\]
Since $\mathcal L w=\Delta w+2U^{-1}\nabla U\cdot\nabla w$, the chain rule gives
\begin{align*}
\mathcal L(U^{-1/2})
&=\frac12U^{-3/2}G+\frac34U^{-5/2}|\nabla U|^2-U^{-5/2}|\nabla U|^2\\
&=\frac12U^{-5/2}\left(UG-\frac12|\nabla U|^2\right).
\end{align*}
Since $j_0(t)$ and $\Phi_*(t)/t$ tend to zero as $t\downarrow0$, by \eqref{eq:shiftP} and \eqref{eq:limitH} there exists $t_*>0$ such that, on $\{P_U>S/2,\ U<t_*\}$,
\[
\frac{|\nabla U|^2}{U^{\kappa+1}}\ge\frac{S}{4b^2},\qquad
0\le\frac{UG}{U^{\kappa+1}}\le\kappa\frac{\Phi_*(U)}U\le\frac{S}{16b^2}.
\]
It follows from \eqref{eq:limitP} and the preceding expression for $\mathcal L(U^{-1/2})$ that
\begin{equation}\label{eq:strict}
\mathcal L P_\epsilon\ge\frac{\epsilon S}{32b^2}U^{\kappa-3/2}>0\quad\text{on }\{P_U>S/2,\ U<t_*\}.
\end{equation}
The inequality holds in the weak sense (equivalently, after multiplying by $U^2$ in divergence form). It also holds for translated limits with the same primitives, since only \eqref{eq:limitH}--\eqref{eq:limitP} are used.

Set $S_\epsilon=\sup_{\R^N\setminus\Sigma}P_\epsilon$. Since $P_\epsilon\le P_U$ and $P_\epsilon\to P_U$ pointwise as $\epsilon\downarrow0$, we have $S_\epsilon\to S$. Fix $\epsilon>0$ small enough that $S_\epsilon>S/2$, and choose a maximizing sequence $(x_k)$ for $P_\epsilon$. For sufficiently large $k$,
\[
\epsilon U(x_k)^{-1/2}=P_U(x_k)-P_\epsilon(x_k)\le S/2,
\]
so $U(x_k)\ge(2\epsilon/S)^2$. Suppose that $U(x_k)\le t_*/2$ along a subsequence. By Lemma~\ref{lem:compact}(iv), a subsequence of $U(x_k+\cdot)$ converges to a profile $\widetilde U$ with a regular origin and the same primitive $J$. By regular convergence, the corresponding penalized rigidity function $\widetilde P-\epsilon\widetilde U^{-1/2}$ attains its maximum $S_\epsilon$ at zero, where
\[
\widetilde P(0)>S/2,\qquad \widetilde U(0)\le t_*/2.
\]
Hence \eqref{eq:strict} holds in a neighborhood of zero. Since the operator is locally uniformly elliptic there, this contradicts the maximum principle. Thus $U(x_k)>t_*/2$ for all sufficiently large $k$. Using $P_U\ge P_\epsilon$ gives $\sup_{\{U\ge t_*/2\}}P_U\ge S_\epsilon$. Letting $\epsilon\downarrow0$, we conclude that
\[
\sup_{\{U\ge t_*/2\}}P_U=S,
\]
where the supremum is taken over regular points.

\emph{Step 2. A profile with constant rigidity function.} Choose regular points $z_k$ such that $P_U(z_k)\to S$ and $U(z_k)\ge t_*/2$. By Lemma~\ref{lem:compact}(iv), a subsequence of $U(z_k+\cdot)$ converges to a profile $W$ with the same primitive $J$. Let $P_W$ and $\Sigma_W$ denote the corresponding rigidity function and set of poles. We have $P_W\le S$ on the regular set. Choose any $r>0$ such that $\partial B_r\cap\Sigma_W=\varnothing$. By the inverse-power convergence of Lemma~\ref{lem:compact}, the translated profiles have no poles on $\partial B_r$ for large $k$. Applying \eqref{eq:MP} on $B_r(z_k)$ gives
\[
P_U(z_k)\le\max_{|x|=r}P_U(z_k+x).
\]
Letting $k\to\infty$, we obtain $S\le\max_{\partial B_r}P_W\le S$. Thus $P_W$ attains its maximum at a regular point, regardless of whether the origin of $W$ is a pole.

Since $\R^N\setminus\Sigma_W$ is connected and $W^2$ is locally uniformly positive there, the strong maximum principle applied to \eqref{eq:limitP} yields
\[
P_W\equiv S,\qquad D^2(W^{-b})-\frac{\Delta(W^{-b})}{N}\Id=0.
\]
By the consequence of Lemma~\ref{lem:identity}, $W^{-b}$ is a quadratic polynomial, nonnegative on $\R^N$ by continuity of its extension across the poles. Since $J(1)>0$, \eqref{eq:min} excludes a constant positive profile. Completing the square gives
\[
W(x)=(a_0+a_1|x-x_0|^2)^{-1/b},\qquad a_0\ge0,\quad a_1>0.
\]
Using the identity $2(1+1/b)=N$, a direct calculation on the regular set gives
\begin{equation}\label{eq:bubblelap}
-\Delta W=N(N-2)a_0a_1W^{p_S}.
\end{equation}
Indeed, for $A(r)=a_0+a_1r^2$ and $r=|x-x_0|>0$,
\[
-\Delta W=\frac{2Na_1}{b}A^{-1/b-2}\left(A-\frac{2a_1(1+1/b)}{N}r^2\right)
=\frac{2Na_0a_1}{b}A^{-1/b-2}.
\]
If $a_0=0$, then $W$ is a Newtonian pole. Since $W$ is harmonic off $x_0$, strictly decreasing in $r>0$, and its range there is $(0,\infty)$, \eqref{eq:limitH} implies $J'=0$ almost everywhere on $(0,\infty)$. Thus $J$ is constant.

If $a_0>0$, set $c=N(N-2)a_0a_1$ and $M=\max W$. By \eqref{eq:bubblelap} and \eqref{eq:limitH},
\[
J'(t)=ct^{b-1}\quad\text{for a.e. }0<t<M.
\]
The passage from radii to amplitudes is justified by $W'(r)\ne0$ for $r>0$. Integrating this equality and $\Phi_*'=tJ'$ from zero gives
\[
j_0(t)=\frac cb t^b,\qquad \Phi_*(t)=\frac c\kappa t^\kappa\quad(0<t\le M).
\]
Evaluating \eqref{eq:shiftP} at $x_0$, where $\nabla W=0$ and $W=M$, yields $S=b^2cM^b/\kappa$. This proves \eqref{eq:bubbleJ}.

\emph{Step 3. Bound for the original profile.} Assume that $W$ is a bubble with maximum $M$. We claim that $U\le M$. Otherwise, the open set $\Omega_M=\{U>M\}$ (including poles) is nonempty, while its complement is nonempty by \eqref{eq:min}, since $J(M)>0$. Choose $y\in\Omega_M$ and set $d=\operatorname{dist}(y,\R^N\setminus\Omega_M)>0$. Then $B_d(y)\subset\Omega_M$ and there exists $x\in\partial\Omega_M$ with $|x-y|=d$. Since $U$ diverges near every pole, $x$ is a regular point. We may therefore shrink the ball, preserving the tangency at $x$, so that its closure contains no pole. Applying Hopf's boundary point lemma to the positive superharmonic function $U-M$ in this smaller ball, we obtain $U(x)=M$ and $|\nabla U(x)|>0$. By \eqref{eq:bubbleJ} and \eqref{eq:shiftP},
\[
P_U(x)=b^2\frac{|\nabla U(x)|^2}{M^{\kappa+1}}+\frac{b^2c}{\kappa}M^b>S,
\]
which contradicts the definition of $S$. Thus $U\le M$, and in particular $U$ has no poles.
\end{proof}

We now classify bounded profiles and profiles having a pole. Both classifications will be used in Section~3.

\begin{lemma}\label{lem:rigidity}
Let $U$ be a profile of Lemma~\ref{lem:compact}.
\begin{enumerate}
\item[(i)] If $J(1)>0$ and $U$ is bounded and everywhere regular, a limit of its translations is a Sobolev bubble. If $U$ attains its maximum, then $U$ itself is a Sobolev bubble. Every bounded positive entire solution of \eqref{eq:main} has the form \eqref{eq:bubble}.
\item[(ii)] If $U$ has a pole at $z$, then $J$ is constant and $U(x)=m|x-z|^{2-N}$ for some $m>0$.
\end{enumerate}
\end{lemma}
\begin{proof}
(i) Let $J(1)>0$ and assume that $U$ is bounded and everywhere regular. If $j_0\equiv0$, then by \eqref{eq:limPhi} and \eqref{eq:limitH}, $U$ is a positive harmonic function on $\R^N$, hence constant. This contradicts \eqref{eq:min}. Thus $j_0>0$ by \eqref{eq:j0} and, by \eqref{eq:min}, $\inf_{\R^N}U=0$.

\emph{Step 1. Positivity of $\sup P_U$.} Assume, by contradiction, that $P_U\le0$. We will construct a positive superharmonic function from $U$ and use it to obtain decay of the weighted energy. Then, by \eqref{eq:shiftP},
\begin{equation}\label{eq:Pneg}
\frac{|\nabla U|^2}{U^{\kappa+1}}\le bj_0(U)-(\kappa+1)\frac{\Phi_*(U)}U.
\end{equation}
Set $M_0=\sup U$ and $I_0(t)=\int_0^t j_0(s)\dd s>0$. Since each $t\in(0,M_0)$ belongs to the range of $U$, the right-hand side of \eqref{eq:Pneg} is nonnegative on this amplitude interval. Using $\Phi_*(t)=tj_0(t)-I_0(t)$, we obtain
\[
2t I_0'(t)=2tj_0(t)\le(\kappa+1)I_0(t),\qquad 0<t<M_0.
\]
Hence $t^{-1-b/2}I_0(t)$ is nonincreasing. By this fact and the monotonicity of $j_0$, for $0<t\le M_0$ we have
\[
j_0(t)\ge\frac{I_0(t)}t\ge\frac{I_0(M_0)}{M_0^{1+b/2}}t^{b/2}.
\]
To use the preceding lower bound, introduce
\[
H(t)=\int_0^t j_0(s)^{1/b}\dd s.
\]
Then $H(t)\ge ct^{3/2}$ on $(0,M_0]$. We claim that $H(U)$ is superharmonic. Indeed, by \eqref{eq:limitH}, on $\{\nabla U\ne0\}$ we have
\[
-\Delta H(U)=j_0(U)^{1/b-1}j_0'(U)
\left(U^{\kappa+1}j_0(U)-\frac{|\nabla U|^2}{b}\right)\ge0,
\]
where the sign follows from \eqref{eq:Pneg} and $j_0'\ge0$. On $\{\nabla U=0\}$, the chain rule gives $-\Delta H(U)=H'(U)(-\Delta U)\ge0$ almost everywhere. This weak chain rule is applicable because $H'$ is locally Lipschitz on positive amplitudes; the exceptional amplitudes are handled by the coarea argument of Lemma~\ref{lem:compact}. This proves the claim.

Since $H$ is increasing, $H(t)\le tj_0(t)^{1/b}\le tJ(t)^{1/b}$, and \eqref{eq:min} gives
\[
\min_{|x|=r}H(U(x))=H(m_0(r))\le Cr^{2-N}.
\]
Fix $1<p<\min\{\kappa,4/3\}$. By \eqref{eq:harnack} applied to the positive superharmonic function $H(U)$,
\[
\int_{B_R}H(U)^p\dd x\le CR^{N-(N-2)p}.
\]
Since $U$ is bounded, $H(U)\ge cU^{3/2}$ and $3p/2<2$, we have $U^2\le CH(U)^p$. Consequently,
\[
\frac1{R^2}\int_{B_{2R}}U^2\dd x\le CR^{(N-2)(1-p)}\longrightarrow0.
\]
By \eqref{eq:energy} and \eqref{eq:limitP}, this implies $T_U=0$ and $P_U$ constant. As in Step 2 of Lemma~\ref{lem:maxprofile}, $U^{-b}$ is a quadratic polynomial. Since $U$ is positive, bounded and nonconstant, $U$ must be a regular bubble. The calculation leading to \eqref{eq:bubbleJ} then gives $P_U>0$, a contradiction.

Thus $\sup P_U>0$.

\emph{Step 2. Classification.} By Lemma~\ref{lem:maxprofile}, a translated limit is either a bubble or a pure Newtonian pole. Since each translate is bounded by $M_0$, the latter possibility is excluded. Hence the translated limit is a bubble with maximum $M\le M_0$. The last assertion of Lemma~\ref{lem:maxprofile} gives $U\le M$. Thus $M=M_0$. If $U$ attains $M$ at $x_0$, then $\nabla U(x_0)=0$ and, by \eqref{eq:bubbleJ},
\[
P_U(x_0)=\frac{b^2c}{\kappa}M^b=\sup P_U.
\]
By the strong maximum principle and \eqref{eq:limitP}, $T_U=0$. Thus $U$ itself is a bubble.

For a bounded original solution $u$, set $U_j=u$ and $f_j=f$. By Lemma~\ref{lem:min}, $J(u)\le J(\sup_{\R^N}u)<\infty$. Since $u(0)>0$ and $J(1)>0$, both assumptions of Lemma~\ref{lem:compact} hold. Thus the preceding result applies with $\zeta=0$. By \eqref{eq:bubbleJ}, $f(t)=ct^{p_S}$ on $(0,M]$, where $M=\sup u$. Hence $c^{1/(p_S-1)}u$ solves the critical power equation and is smooth by local elliptic regularity. The classification in \cite[Corollary 8.2(b)]{CGS} gives \eqref{eq:bubble}. This proves (i).

(ii) By translation, assume that $U$ has a pole at zero of mass $(N-2)\om m$, $m>0$.

\emph{Step 1. Constancy of $J$.} Assume, by contradiction, that $J$ is nonconstant. By the limiting form of \eqref{eq:ratioJ}, $J(1)>0$. We use the integral remainder in \eqref{eq:strongmin} to obtain a strict bound involving the mass of the pole.

By \eqref{eq:atomlower} and \eqref{eq:atom}, the spherical minimum $w(s)$, with $s=r^{2-N}$, satisfies
\[
m\le\frac{w(s)}s\le r^{N-2}\bar U(r),
\]
where $\bar U$ is the spherical mean. As $r\downarrow0$, the right-hand side tends to $m$ along almost every radius by \eqref{eq:atom}. Since $w(s)/s$ is nonincreasing by $d\le1$, it follows that $w(s)/s\to m$ as $s\to\infty$. Since $w'$ is nonnegative and nonincreasing, its limit at infinity equals $\lim_{s\to\infty}w(s)/s=m$ (integrate $w'$ from any fixed positive $s_0$ and divide by $s$). Consequently,
\[
d(s)\longrightarrow1,\qquad Z(s)\longrightarrow m^{-b}\quad(s\to\infty)
\]
at differentiability points. If $U=m|x|^{2-N}$ off the poles, \eqref{eq:limitH} forces $J$ to be constant, as in Lemma~\ref{lem:maxprofile}. Otherwise, the nonnegative superharmonic function $U-m|x|^{2-N}$ is strictly positive on the connected regular set, by the strong minimum principle. In particular, on a sphere avoiding poles, $w(s)>ms$, so that $Z$ is not constant. Since $Z$ is locally absolutely continuous and $Z'=bZ(1-d)/s\ge0$, there exist $0<s_1<s_2$ with
\[
I:=\int_{s_1}^{s_2}(1-d^2)Z'\dd s>0.
\]
Indeed, wherever $Z'>0$ we have $d<1$. By the limiting form of \eqref{eq:strongmin}, for almost every $S>s_2$,
\[
\frac{J(w(S))}{C_N}\le\left(1-\frac{d(S)^2}{N-1}\right)Z(S)-I.
\]
Letting $S\to\infty$ along differentiability points and using $w(S)\to\infty$, we obtain both finiteness of $J_\infty$ and the strict bound
\begin{equation}\label{eq:strictmass}
J_\infty\le\frac{(N-2)^3}{2}m^{-b}-C_N I<\frac{(N-2)^3}{2}m^{-b}.
\end{equation}
Since $J$ is bounded, \eqref{eq:limPhi} gives $\Phi_*(t)/t\to0$ as $t\to\infty$. For a small differentiability radius $r>0$, let $x=r\omega$ be a spherical minimizer of $U$. There are no other poles near zero, and at $x$ we have $\nabla U(x)=m_0'(r)\omega$, where $m_0(r)=w(r^{2-N})$. This follows by differentiating $U(r\omega)-m_0(r)$ at its zero minimum and using the vanishing tangential gradient. Thus, since $m_0'(r)=-(N-2)r^{1-N}w'(s)$,
\[
b^2\frac{|\nabla U(x)|^2}{U(x)^{\kappa+1}}=4Z(s)d(s)^2.
\]
Using this identity in \eqref{eq:shiftP}, and letting $r\downarrow0$ along these radii, we find
\[
P_U(x)\longrightarrow4m^{-b}-b^3(J_\infty-\zeta)>0,
\]
by \eqref{eq:strictmass} and $b^3(N-2)^3/2=4$. Hence $\sup P_U>0$. Since $J$ is nonconstant, Lemma~\ref{lem:maxprofile} yields a translated bubble and excludes poles in $U$, a contradiction. Therefore $J$ is constant.

\emph{Step 2. Identification of the profile.} Since $J$ is constant, $\Phi_*\equiv j_0\equiv0$, and \eqref{eq:limitH} makes $U$ harmonic on its regular set. Choose a ball $B_\eta$ about zero containing no other pole. The local Newtonian representation and \eqref{eq:atomlower} yield
\[
U(x)=m|x|^{2-N}+h(x)\quad(0<|x|<\eta),
\]
where $h$ is nonnegative and harmonic on $B_\eta$. By \eqref{eq:shiftP}, $P_U=b^2|\nabla U|^2/U^{\kappa+1}$. Suppose that $h(0)>0$. Since $h$ and its gradient are bounded near zero and $h$ is continuous, there exist $c,C>0$ such that, for sufficiently small $r=|x|>0$,
\[
U(x)\ge mr^{2-N}(1+cr^{N-2}),\qquad
|\nabla U(x)|\le (N-2)mr^{1-N}(1+Cr^{N-1}).
\]
Using $(N-2)(\kappa+1)=2N-2$ and $b(N-2)=2$, we obtain
\[
P_U(x)\le4m^{-b}\frac{(1+Cr^{N-1})^2}{(1+cr^{N-2})^{\kappa+1}}<4m^{-b}
\]
for sufficiently small $r>0$, since $Cr^{N-1}<cr^{N-2}$ and $\kappa+1>2$. On the other hand, boundedness of $h$ and $\nabla h$ gives
\[
\lim_{x\to0}P_U(x)=4m^{-b}.
\]
Thus the maximum of $P_U$ on any sufficiently small sphere is strictly less than this limit, contradicting \eqref{eq:MP}. Hence $h(0)=0$, and the minimum principle gives $h\equiv0$ on $B_\eta$.

Finally, by \eqref{eq:atomlower}, $U-m|x|^{2-N}$ is nonnegative and harmonic on the connected regular set, and vanishes on $B_\eta\setminus\{0\}$. By the strong minimum principle it vanishes on the whole regular set. There cannot be another pole, since $m|x|^{2-N}$ is bounded near any other point and $U$ diverges at each pole. This proves (ii).
\end{proof}

\section[Proof of the main theorem]{Proof of Theorem~\ref{thm:main}}
We first establish the sharp bound for $R_f$ and construct solutions in the equality case. For the converse, by Lemma~\ref{lem:rigidity}(i), the only remaining issue is the boundedness of every positive entire solution.

\begin{proof}[Proof of Theorem~\ref{thm:main}]
(i) Let $A>0$. If $J(A)=\infty$, then $R_f(A)=\infty>N$. Suppose that $J(A)<\infty$. By \eqref{eq:Jbound}, $t^{-b}J(t)$ is nonincreasing, and hence
\[
J(t)\ge J(A)\left(\frac{t}{A}\right)^b,\qquad 0<t\le A.
\]
Since $f(t)=t^{\kappa+1}J'(t)$ and $J(0+)=0$, integration by parts yields
\begin{align*}
F(A)&=A^{\kappa+1}J(A)-(\kappa+1)\int_0^A t^\kappa J(t)\dd t\\
&\le A^{\kappa+1}J(A)-\frac{(\kappa+1)J(A)}{A^b}\int_0^A t^{\kappa+b}\dd t\\
&=\frac{b}{2\kappa}A^{\kappa+1}J(A)=\frac1N A^{\kappa+1}J(A),
\end{align*}
where we used $\kappa+b+1=2\kappa$. This proves $R_f(A)\ge N$. By continuity of $J$ and its preceding lower bound, equality holds precisely when
\[
J(t)=J(A)\left(\frac{t}{A}\right)^b,\qquad 0<t\le A.
\]
Differentiating and using $p_S=2\kappa-1$ gives $f(t)=bJ(A)A^{-b}t^{p_S}$ for $0<t\le A$. Conversely, if $f(t)=ct^{p_S}$ on $(0,A]$, direct integration gives $R_f(A)=N$. This proves (i).

(ii)--(iii) Assume first that $R_f(A)=N$ for some $A>0$. By (i), there exists $c>0$ such that $f(t)=ct^{p_S}$ on $(0,A]$. Choose $a_0,a_1>0$ satisfying
\[
a_0^{-1/b}\le A,\qquad N(N-2)a_0a_1=c.
\]
Let $u$ be given by \eqref{eq:bubble}, with any $x_0\in\R^N$. Then $0<u\le A$ in $\R^N$. By \eqref{eq:bubblelap},
\[
-\Delta u=cu^{p_S}=f(u)\qquad\text{in }\R^N.
\]
This proves the sufficiency in (ii) as well as the converse assertion in (iii) for any compatible pair $a_0,a_1$.

We now prove boundedness. Let $u$ be a positive entire solution of \eqref{eq:main}. By Remark~(i) we use its positive continuous representative, and by Lemma~\ref{lem:min}, $J$ is finite on $(0,\infty)$. Assume that $\sup_{\R^N}u=\infty$. We distinguish two cases.

\emph{Case 1.} $J_\infty<\infty$.

Choose points $z_j$ such that $u(z_j)\to\infty$, and set $U_j(x)=u(z_j+x)$. Since $J(U_j)\le J_\infty$, $J(1)>0$ and $U_j(0)\to\infty$, Lemma~\ref{lem:compact} yields a profile with the same primitive $J$ and a pole at zero. By Lemma~\ref{lem:rigidity}(ii), $J$ is constant, contradicting $J'(t)=t^{-\kappa-1}f(t)>0$ for $t>0$.

\emph{Case 2.} $J_\infty=\infty$.

We construct two limiting profiles by rescaling $u$ about the same centers: an inner bubble of maximum one and an outer Newtonian pole. The outer scale is chosen so that the pole coefficient exceeds the Newtonian decay coefficient of the bubble. The rigidity identity will force these coefficients to coincide.

\emph{Step 1. The inner profile.} We select the centers by two maximizations on balls. Choose $y_j$ such that $u(y_j)\to\infty$, and set $r_j=1+|y_j|$. Let $z_j$ be a maximum point of
\[
x\longmapsto (r_j-|x-y_j|)\sqrt{J(u(x))}
\]
on $\overline B_{r_j}(y_j)$. Set $A_j^0=u(z_j)$ and $\ell_j=r_j-|z_j-y_j|$. By maximality,
\[
\ell_j\sqrt{J(A_j^0)}\ge r_j\sqrt{J(u(y_j))}.
\]
Since $\ell_j\le r_j$ and $J$ is strictly increasing, $A_j^0\ge u(y_j)\to\infty$. For $x\in B_{\ell_j/2}(z_j)$, we have $r_j-|x-y_j|\ge\ell_j/2$. Thus
\[
J(u(x))\le4J(A_j^0)\qquad\text{in }B_{\ell_j/2}(z_j).
\]
We next choose a maximum point $x_j$ of
\[
x\longmapsto\left(\frac{\ell_j}{4}-|x-z_j|\right)u(x)^{b/2}
\]
on $\overline B_{\ell_j/4}(z_j)$. Set $A_j=u(x_j)$ and $e_j=\ell_j/4-|x_j-z_j|$. By maximality,
\[
e_j A_j^{b/2}\ge\frac{\ell_j}{4}(A_j^0)^{b/2},\qquad A_j\ge A_j^0.
\]
Define
\[
\lambda_j=(A_j^bJ(A_j))^{-1/2},\qquad U_j(y)=\frac{u(x_j+\lambda_j y)}{A_j}.
\]
The preceding two inequalities imply
\[
\frac{e_j}{\lambda_j}\ge\frac{\ell_j}{4}(A_j^0)^{b/2}\sqrt{J(A_j)}
\ge\frac{r_j}{4}(A_j^0)^{b/2}\sqrt{J(u(y_j))}\longrightarrow\infty.
\]
For any fixed $R>0$ and all sufficiently large $j$, the ball $B_{\lambda_jR}(x_j)$ lies inside $B_{\ell_j/4}(z_j)$. By the second maximization,
\[
U_j(0)=1,\qquad U_j(y)\le\left(1-\frac{\lambda_j R}{e_j}\right)^{-2/b}\quad(|y|\le R).
\]
Moreover, $B_{\ell_j/4}(x_j)\subset B_{\ell_j/2}(z_j)$ and $J(A_j^0)\le J(A_j)$. Therefore
\[
J(u(x))\le4J(A_j)\qquad\text{in }B_{\ell_j/4}(x_j).
\]
By \eqref{eq:scale}, the normalized primitive is $J_j(t)=J(A_jt)/J(A_j)$. Hence $J_j(U_j)\le4$ on $B_{\ell_j/(4\lambda_j)}$, whose radius tends to infinity since $\ell_j/4\ge e_j$. Together with $J_j(1)=U_j(0)=1$, this verifies the hypotheses of Lemma~\ref{lem:compact}. By the upper bound on fixed balls and the inverse-power convergence, the limiting profile $U$ is everywhere regular, satisfies $U(0)=1$ and $0<U\le1$, and its limiting primitive takes the value one at amplitude one. By Lemma~\ref{lem:rigidity}(i), $U$ is a bubble centered at zero. Thus, after extraction,
\begin{equation}\label{eq:innerlimit}
U_j\longrightarrow U(y)=(1+a_1|y|^2)^{-1/b}\quad\text{in }C^1_{\loc}(\R^N),\qquad a_1>0.
\end{equation}
To prepare the outer rescaling, set
\[
d_j=\frac{1+|x_j|}{\sqrt{J(A_j)}},\qquad k_j=\frac{\ell_j}{4d_j}.
\]
Since $x_j\in B_{r_j}(y_j)$, we have $1+|x_j|\le2r_j$. The first maximization gives
\[
k_j\ge\frac{\ell_j\sqrt{J(A_j)}}{8r_j}\ge\frac18\sqrt{J(u(y_j))}\longrightarrow\infty.
\]
Consequently,
\begin{equation}\label{eq:outercontrol}
J(u(x))\le4J(A_j)\qquad\text{in }B_{k_jd_j}(x_j).
\end{equation}
Finally, $d_j/\lambda_j=(1+|x_j|)A_j^{b/2}\to\infty$.

\emph{Step 2. The outer profile.} The inner bubble in \eqref{eq:innerlimit} has Newtonian decay coefficient
\[
m_*:=\lim_{r\to\infty}r^{N-2}U(r)=a_1^{-1/b}.
\]
Fix $K>m_*$. By \eqref{eq:innerlimit}, since $r^{N-2}U(r)<m_*$ for every $r>0$, we have
\[
r^{N-2}\max_{|y|=r}U_j(y)<K,\qquad 1\le r\le L,
\]
for each fixed $L>1$ and sufficiently large $j$. On the other hand, by the lower bound $u(x)\ge c(1+|x|)^{2-N}$ following \eqref{eq:lower} and $A_j\lambda_j^{N-2}=J(A_j)^{-1/b}$, for $R>0$ we have
\[
R^{N-2}\max_{|y|=R}U_j(y)\ge cJ(A_j)^{1/b}\left(\frac{\lambda_jR}{1+|x_j|+\lambda_jR}\right)^{N-2}.
\]
Taking $R=C_2d_j/\lambda_j$, the right-hand side becomes
\[
c\left(\frac{C_2}{1+C_2/\sqrt{J(A_j)}}\right)^{N-2}\longrightarrow cC_2^{N-2}.
\]
Choose $C_2$ such that this limit exceeds $K$. By continuity, for large $j$ there exists a first radius $R_j\in[1,C_2d_j/\lambda_j]$ at which $R_j^{N-2}\max_{|y|=R_j}U_j=K$. The convergence on fixed intervals of radii implies $R_j\to\infty$. By construction,
\begin{equation}\label{eq:first}
R_j^{N-2}\max_{|y|=R_j}U_j=K,\qquad r^{N-2}\max_{|y|=r}U_j\le K\quad(1\le r\le R_j).
\end{equation}
Define
\[
B_j=A_jR_j^{2-N},\qquad V_j(y)=R_j^{N-2}U_j(R_j y)=\frac{u(x_j+\lambda_jR_j y)}{B_j}.
\]
Since $B_j^b=A_j^bR_j^{-2}$, by \eqref{eq:scale} the corresponding primitive is $\widehat J_j(t)=J(B_jt)/J(A_j)$.

We check the hypotheses of Lemma~\ref{lem:compact}. By \eqref{eq:outercontrol},
\[
\widehat J_j(V_j(y))\le4\quad\text{for }|y|\le\frac{k_jd_j}{\lambda_jR_j},\qquad
\frac{k_jd_j}{\lambda_jR_j}\ge\frac{k_j}{C_2}\longrightarrow\infty.
\]
Finally, $V_j(0)=R_j^{N-2}\to\infty$, whereas \eqref{eq:first} yields $V_j\le 2^{N-2}K$ on $\partial B_{1/2}$ for large $j$. Thus (b) holds, and Lemma~\ref{lem:compact} applies.

After extraction, $(V_j)$ converges to a profile $V$ having a pole at zero. Lemma~\ref{lem:rigidity}(ii) yields
\begin{equation}\label{eq:purepole}
V(y)=m|y|^{2-N},\qquad y\ne0,\qquad m>0.
\end{equation}
In particular, the convergence is regular on compact subsets of $\R^N\setminus\{0\}$.

\emph{Step 3. Matching of the Newtonian coefficients.} We first show that the weighted trace-free Hessian energy tends to zero. We then use spherical averages of the inverse powers to compare the two coefficients. Denote by $P_j,T_j$ the quantities associated with $V_j$. By \eqref{eq:grad}, $P_j$ is bounded on $B_{2R}$ by a constant independent of $R>1$ for all sufficiently large $j$. By \eqref{eq:identity} and \eqref{eq:energy},
\[
\int_{B_1}V_j^{2+b}|T_j|^2\dd y\le\frac C{R^2}\int_{B_{2R}\setminus B_R}V_j^2\dd y.
\]
Using the regular convergence on the annulus and \eqref{eq:purepole}, we deduce
\[
\limsup_{j\to\infty}\int_{B_1}V_j^{2+b}|T_j|^2\dd y
\le\frac C{R^2}\int_{B_{2R}\setminus B_R}V^2\dd y\le CR^{2-N}.
\]
Since $N\ge3$, letting $R\to\infty$ yields
\begin{equation}\label{eq:vanishenergy}
\int_{B_1}V_j^{2+b}|T_j|^2\dd y\longrightarrow0.
\end{equation}
Notice that the estimate is applied to the regular approximants, and no integrability of $V^2$ at the pole is required.

Set $\delta_j=R_j^{-1}$ and $v_j=V_j^{-b}$. Then
\begin{equation}\label{eq:twoscales}
v_j(\delta_j y)=\delta_j^2 U_j(y)^{-b}.
\end{equation}
For a function $h$, let $\langle h\rangle(r)=\om^{-1}\int_{\mathbb S^{N-1}}h(r\omega)\dd\omega$ denote its spherical mean. For $h(x)=a_0+a_1|x|^2$, the quantity $\langle h\rangle'(r)/r$ is the constant $2a_1$. This motivates the definition
\[
Q_j(r)=\frac{\langle v_j\rangle'(r)}r,\qquad (T_j)_{rr}(r\omega)=\omega\cdot T_j(r\omega)\omega.
\]
Using $\Delta v_j=\partial_r^2v_j+(N-1)r^{-1}\partial_r v_j+r^{-2}\Delta_{\mathbb S^{N-1}}v_j$ and the vanishing integral of the spherical Laplacian, we obtain
\begin{align*}
\langle(T_j)_{rr}\rangle(r)
&=\frac{N-1}{N}\left(\langle v_j\rangle''(r)-\frac{\langle v_j\rangle'(r)}r\right),\\
Q_j'(r)&=\frac{N}{N-1}\frac{\langle(T_j)_{rr}\rangle(r)}r.
\end{align*}
The identities hold almost everywhere, and $Q_j$ is absolutely continuous on closed annuli by the local $W^{2,q}$ regularity of $v_j$ (for any $q>N$).

Since $V_j(0)=\delta_j^{2-N}$, \eqref{eq:comparison} with $y=0$ gives $V_j(x)\ge c(|x|+\delta_j)^{2-N}$. In particular, $V_j(r\omega)^{2+b}\ge cr^{-2(N-1)}$ for $\delta_j\le r\le1$. The following estimate is the key to matching the Newtonian coefficients of the inner and outer profiles. Integrating $Q_j'$ and applying Cauchy--Schwarz on the spheres and in $r$, we obtain
\begin{align}
|Q_j(1)-Q_j(\delta_j)|^2
&\le C\left(\int_{\delta_j}^1 r^{1-N}\langle |T_j|^2\rangle\dd r\right)
\left(\int_{\delta_j}^1 r^{N-3}\dd r\right)\notag\\
&\le\frac C{N-2}\int_{B_1}V_j^{2+b}|T_j|^2\dd y.\label{eq:matching}
\end{align}
Here we used the preceding lower bound and the polar volume factor $r^{N-1}$. By \eqref{eq:vanishenergy}, the right-hand side of \eqref{eq:matching} tends to zero. This estimate holds for every $N\ge3$.

By \eqref{eq:twoscales}, $Q_j(\delta_j)=\langle U_j^{-b}\rangle'(1)$. Hence \eqref{eq:innerlimit} gives $Q_j(\delta_j)\to2a_1$. On the other hand, by \eqref{eq:purepole} and the $C^1$ convergence near the unit sphere, $Q_j(1)\to2m^{-b}$. Thus, by \eqref{eq:matching}, the vanishing of the weighted trace-free Hessian energy forces the Newtonian coefficients of the two profiles to coincide:
\[
m=a_1^{-1/b}=m_*.
\]
But by \eqref{eq:first}, $\max_{|y|=1}V_j(y)=K$, and passing to the limit yields $m=K>m_*$. This contradiction excludes Case 2.

We have shown that every positive entire solution is bounded. By Lemma~\ref{lem:rigidity}(i), it has the form \eqref{eq:bubble}, and $f(t)=ct^{p_S}$ for $0<t\le\max u$, with $c=N(N-2)a_0a_1$ by \eqref{eq:bubblelap}. Part (i) yields $R_f(\max u)=N$. This proves (ii)--(iii) and completes the proof.
\end{proof}

\end{document}